\documentclass[hidelinks,onefignum,onetabnum]{siamart251216}
\usepackage[T1]{fontenc}
\usepackage{lmodern,microtype}
\usepackage{amssymb,mathtools,bm,mathrsfs}
\usepackage{booktabs,array,graphicx,placeins,enumitem,needspace,refcount}
\usepackage[normalem]{ulem}
\graphicspath{{figures/}}
\newsiamthm{assumption}{Assumption}
\newsiamremark{remark}{Remark}
\newsiamremark{example}{Example}
\crefname{assumption}{Assumption}{Assumptions}
\Crefname{assumption}{Assumption}{Assumptions}
\crefname{appendix}{Appendix}{Appendices}
\Crefname{appendix}{Appendix}{Appendices}
\crefname{section}{Section}{Sections}
\Crefname{section}{Section}{Sections}
\crefname{subsection}{Subsection}{Subsections}
\Crefname{subsection}{Subsection}{Subsections}

\renewcommand{\epsilon}{\varepsilon}
\newcommand{\R}{\mathbb R}
\newcommand{\N}{\mathbb N}
\newcommand{\E}{\mathbb E}
\newcommand{\Var}{\operatorname{Var}}

\newcommand{\Cov}{\operatorname{Cov}}
\newcommand{\ind}{\mathbf 1}
\newcommand{\cF}{\mathcal F}

\newcommand{\cR}{\mathcal R}
\newcommand{\Orth}{\mathbb O}
\newcommand{\supp}{\operatorname{supp}}

\newcommand{\mean}{\mathrm{mean}}
\newcommand{\supdim}{\mathrm{sup}}
\newcommand{\trdim}{\mathrm{tr}}
\newcommand{\RW}{\mathrm{RW}}

\newcommand{\wtX}{\widetilde X}
\newcommand{\norm}[1]{\left\lVert#1\right\rVert}
\newcommand{\inner}[2]{\left\langle#1,#2\right\rangle}
\newcommand{\dd}{\mathrm d}

\setlist[itemize]{topsep=3pt,itemsep=2pt}
\setlist[enumerate]{topsep=3pt,itemsep=2pt}
\allowdisplaybreaks

\headers{Brownian Bridge Improves QMC for SDEs on Refined Time Grids}{}

\title{Brownian Bridge Improves Quasi-Monte Carlo for SDEs on Refined
Time Grids}
\author{Du Ouyang\thanks{Centre de Math\'{e}matiques Appliqu\'{e}es, \'{E}cole Polytechnique, Palaiseau 91128, France
     (\email{du.ouyang@polytechnique.edu}).} \and Aodong Guo\thanks{Department of Mathematics, University of Macau,
  Macau SAR, China (\email{YC47928@um.edu.mo}).} \and Xiaoqun Wang\thanks{Department of Mathematical Sciences, Tsinghua University, Beijing 100084, People's Republic of China  
  (\email{wangxiaoqun@mail.tsinghua.edu.cn}).}}
\hypersetup{pdftitle={Brownian Bridge Improves Quasi-Monte Carlo for SDEs on Refined Time Grids}}
\begin{document}
\maketitle
\begin{abstract}
We consider the computation of $\mathbb{E}[f(X_T)]$ by quasi-Monte Carlo (QMC) methods, where
$X_T$ is the terminal value of the solution of a stochastic differential
equation (SDE) driven by Brownian motion.
Discretizing the SDE by the Euler--Maruyama (EM) scheme with $m$ time steps gives the EM integrand. The
Brownian motion can be generated by the random walk (RW),
Brownian bridge (BB), or other constructions.
The construction changes neither the integral nor the Monte
Carlo variance, but it can change the QMC error. For a fixed,
relatively small number of time steps, earlier studies showed
that BB does not always outperform RW. In this paper, we show that on
refined time grids, i.e., when $m$ is large, BB has an advantage over RW
in the effective dimensions of the EM integrand.
Under suitable assumptions, we prove that
the truncation dimension under BB remains bounded as $m$ increases,
whereas that under RW grows linearly with $m$.
Moreover, we prove that the mean and superposition dimensions under BB
remain bounded, and the limiting dimensions are not larger than those under RW.
We also prove similar results for the principal component analysis 
construction of Brownian motion.
Numerical experiments illustrate these comparisons and show smaller
randomized QMC errors under BB on the tested refined grids.
\end{abstract}
\section{Introduction}\label{sec:introduction}

Computing expectations of stochastic differential equation (SDE) solutions is a standard task in computational science. For example, derivative prices can be expressed as expectations of payoffs depending on the simulated state or path \cite{AcworthBroadieGlasserman1998}, and by the Feynman--Kac theorem, solutions of parabolic partial differential equations can be represented as expectations of SDE solutions \cite{karatzas1991brownian}. We consider the computation of $\E[f(X_T)]$ for a given function $f:\R^d\to\R$, where $X_T$ is the terminal value of the solution of the SDE
\begin{equation}\label{eq:intro-sde}
 \dd X_t=b(t,X_t)\,\dd t+\sigma(t,X_t)\,\dd W_t,
 \qquad X_0=x_0,\qquad t\in[0,T],
\end{equation}
and $W$ is a standard $d$-dimensional Brownian motion, $b:[0,T]\times\R^d\to\R^d$ is the drift and $\sigma:[0,T]\times\R^d\to\R^{d\times d}$ is the diffusion coefficient. We assume $d=1$ for notational simplicity, so that our findings can be presented clearly; the multidimensional case requires more involved notation.

When an explicit solution is unavailable, the computation involves two approximation steps. First, we approximate $X_T$ by the Euler--Maruyama (EM) scheme with $m$ uniform time steps. The EM approximation of $f(X_T)=:F$ can be written as $F^{(m)}(\bm Z)$, where $\bm Z$ is the vector of the $m$ normalized Brownian increments, a standard Gaussian random vector in $\R^m$, and $F^{(m)}:\R^m\to\R$ is called the \emph{EM integrand}; see \cref{sec:em-integrand}.
Second, we approximate $\E[f(X_T)]$ by $\E[F^{(m)}(\bm Z)]$, which can be written as an
integral of $F^{(m)}\circ\Phi^{-1}$ over $(0,1)^m$, where $\Phi^{-1}$ is the
standard Gaussian quantile function applied componentwise. The integral
can be approximated by an equal-weight quadrature rule of the form
\begin{equation}\label{eq:intro-quadrature}
 Q_N(F^{(m)}\circ \Phi^{-1}):=\frac1N\sum_{n=1}^N
               F^{(m)}(\Phi^{-1}(\bm y_n)),
\end{equation}
where $P_N:=\{\bm y_1,\ldots,\bm y_N\}\subset(0,1)^m$.
Monte Carlo (MC) uses independent uniformly distributed points, whereas
quasi-Monte Carlo (QMC) uses deterministic low discrepancy point sets
or sequences. For the \emph{sampling error}
$Q_N(F^{(m)}\circ \Phi^{-1})-\E[F^{(m)}(\bm Z)]$, MC has root mean square
error (RMSE) $O(N^{-1/2})$.  If $F^{(m)}\circ\Phi^{-1}$ has bounded Hardy--Krause variation, QMC achieves the convergence rate $O(N^{-1+\epsilon})$
for every $\epsilon>0$ \cite{dick2010,Hlawka1972,Niederreiter1992}.
However, the integrand $F^{(m)}\circ\Phi^{-1}$ may be unbounded
near the boundary of the unit cube, so its Hardy--Krause variation
need not be finite. To address this issue, Owen \cite{owen2006a} established QMC error bounds for unbounded integrands under boundary growth conditions.
Ouyang et al. \cite{ouyang2024achieving} studied unbounded
Gaussian integrands through growth conditions and used the projection method. They proved that the QMC convergence rate
can retain the order $O(N^{-1+\epsilon})$ for every $\epsilon>0$
under suitable smoothness and polynomial-growth conditions,
with an implied constant that may depend on $m$ and $\epsilon$. For the EM integrand $F^{(m)}$, Ouyang et al. \cite{ouyang2026sdeqmc}
used this projection method to prove that the sampling error of
randomized QMC (RQMC) converges at the nearly first-order rate
$O(N^{-1+\epsilon})$ for every $\epsilon>0$, with an implied constant that may depend on $m$.

To approximate the target $\E[F]$, we need to take the number of time
steps large enough that the \emph{discretization error}
$\E[F^{(m)}(\bm Z)]-\E[F]$ is small. So the nominal dimension $m$ is large,
which is unfavorable for QMC. Numerical results, however, show that the RQMC error remains stable
as $m$ increases and is superior to MC 
\cite{ouyang2026sdeqmc,OuyangWang2026submitted}.

Ouyang and Wang \cite{OuyangWang2026submitted} partially explained
this stability and superiority through the effective dimensions
of $F^{(m)}$ under the random walk (RW) construction, which uses
independent Brownian increments. They proved that, as
$m$ increases, the superposition dimension remains bounded and the mean
dimension converges to a finite limit. Thus $F^{(m)}$ has a bounded superposition dimension and mean dimension as $m$ tends to infinity, which explains partially why QMC remains effective in SDE simulation even when $m$ is large.

It is also worth noting that QMC performance depends on
how Brownian paths are constructed from Gaussian inputs. Different
constructions can be represented by replacing $F^{(m)}(\bm z)$ with
$F^{(m)}(A\bm z)$, where
$A\in\R^{m\times m}$ is an orthogonal matrix. Such transformations leave $\E[F^{(m)}(\bm Z)]$ and
the MC error unchanged but alter the structure of the integrand, and
hence can affect the QMC error.

Many studies show that the Brownian bridge (BB) and principal
component analysis (PCA) constructions can improve QMC.
Caflisch et al. \cite{caflisch1997Valuation} used the BB
construction in QMC for mortgage valuation to reduce the effective
dimension. Acworth et al. \cite{AcworthBroadieGlasserman1998} compared
the RW, BB, and PCA constructions in QMC
for option pricing. For several option-pricing problems, BB and PCA
reduce the effective dimensions to values that are essentially
insensitive to the nominal dimension
\cite{wang2006Effects,wang2003effectivea}. For a simplified geometric
Brownian motion model, Wang and Sloan \cite{WangSloan2007} obtained QMC
error bounds independent of the number of time steps for BB and PCA,
while the bound for RW grows exponentially with that number. Other methods for choosing good constructions
were studied in \cite{wang2009Dimension,he2014Good}. Ouyang, Dick and Ye \cite{ouyang2026randomly} used the BB construction to
prove QMC error bounds that are uniform in the number of time steps.

However, other studies show that BB does not always help. Papageorgiou \cite{Papageorgiou2002} gave a path-dependent digital payoff for which QMC with RW was more accurate than with BB, with $m=2$, $64$, and $128$ time steps, and concluded that BB does not offer a consistent advantage in QMC. Wang and Sloan \cite{wang2010QuasiMonte} established an equivalence principle: a preference among RW, BB, and PCA can be reversed by changing the payoff. Wang \cite{wang2006Effects} also gave an example in which BB and PCA increase the effective dimension. These results rule out a universal QMC error ordering by using RW, BB and PCA. The advantage of BB is therefore usually regarded as problem dependent. All these comparisons, however, are made for a fixed number of time steps. In SDE simulation, the payoff is fixed and a refined time grid is needed to reduce the discretization error. Whether BB has an advantage over RW on refined time grids, i.e., when the number of time steps is large, has not been answered.

It is therefore natural to study the effect of BB on
refined time grids, i.e., as $m\to\infty$. The effective dimension is a
good tool for this purpose, since it describes how the variance of the
integrand is distributed over the inputs and their interactions.
Ouyang and Wang \cite{OuyangWang2026submitted} studied the effective
dimension only under RW. In this paper, we study the
truncation, superposition, and mean dimensions
\cite{caflisch1997Valuation,liu2006MeanDimension} under BB; their
definitions are recalled in \Cref{sec:framework}. The BB
construction first generates the end state $W_T$ and then fills in the path on finer
and finer intervals \cite{glasserman2004}, so the later inputs only
contribute small fluctuations. We also consider the PCA construction.

Our main finding is that BB has an advantage over RW on refined time grids (i.e., when $m$ is large).
For every SDE functional whose EM approximations
converge in $L^2$, the truncation dimension under BB remains bounded as the number of time steps $ m$ increases,
whereas under RW it grows linearly with $m$. In the limit, BB does not increase the superposition dimension, nor the mean dimension. Thus BB concentrates
the variance of the EM integrand on a bounded number of leading
coordinates on every sufficiently refined grid. This is the situation in which QMC is most effective. The negative results on BB \cite{Papageorgiou2002} are therefore effects of
coarse grids, not evidence against BB in SDE simulation. This does not
contradict the equivalence principle of \cite{wang2010QuasiMonte}, which
changes the payoffs for a fixed number of time steps; we fix the SDE
functional and allow the number of time steps to increase. Similar
results hold for PCA.

The digital option of Papageorgiou~\cite{Papageorgiou2002} illustrates
this transition. It satisfies
the $L^2$ assumption of the truncation theorem in
\cref{sec:gaussian-projection}. In our experiments, its BB
truncation dimension stays small while the RW truncation
dimension grows with $m$, and RQMC with BB is less
accurate than with RW for $m\le512$ but more accurate for $m\ge1024$
(\cref{sec:digital-option}).

The main contributions of this paper are as follows.
We state them for BB; all of them also hold for PCA.
\begin{itemize}
\item The RW truncation dimension grows linearly with the number of time steps.
In contrast, the BB truncation
dimension remains bounded for every fixed variance tolerance
(\cref{thm:truncation-dichotomy}).

\item The limiting mean dimension
under BB is smaller than or equal to that under RW
(\cref{thm:basis-dimension-limits}).
The mean dimension under any construction can be bounded by the RW mean dimension plus a constant divided by the number of time steps, for all sufficiently large $m$ (\cref{thm:mean-near-max}).
We also establish a necessary and sufficient condition for strict
inequality between the limits
(\cref{thm:strict-mean-limit}).

\item The limiting superposition dimension under BB is smaller than or
equal to that under RW (\cref{cor:superposition-limit}).
We further compare the superposition dimensions on sufficiently
large grids with an arbitrarily small tolerance margin and bound them
uniformly over orthogonal constructions (\cref{thm:superposition-bounds}).
\end{itemize}

Numerical examples compare the truncation and mean dimensions and the
sampling errors of MC and RQMC, supporting the theoretical findings.

The paper is organized as follows.
\Cref{sec:framework} introduces the notation, Brownian constructions,
and effective dimensions.
\Cref{sec:gaussian-projection} establishes the truncation dimension bounds.
\Cref{sec:mean-superposition} compares the mean dimension limits and gives
an upper bound for the EM integrands.
\Cref{sec:superposition} establishes the superposition dimension results.
\Cref{sec:numerics} presents the numerical examples.
Appendix~\ref{app:constructions} gives construction details.
Appendix~\ref{app:numerical-details} gives the numerical formulas and
estimation details.

\section{Euler--Maruyama approximation and Brownian motion constructions}\label{sec:framework}
We write
$\N:=\{1,2,\ldots\}$ and $\N_0:=\N\cup\{0\}$, and fix $T>0$. For
$m\in\N$, we use the uniform grid $\mathscr G:=\{0 = t_0<t_1<\ldots<t_m = T\}$
with $t_i:=i\Delta t$ and $\Delta t:=T/m$. We denote by $\mathbb H:=L^2(0,T)$ the Hilbert space with
inner product $\inner{h}{g}_{\mathbb H}:=\int_0^T h(t)g(t)\,\dd t$, by $\|\cdot\|_2$ both the
Euclidean norm on $\R^m$ and the norm of $L^2(\Omega)$, by $I_m$ the
$m\times m$ identity matrix, and by $\Orth(m)$ the set of $m\times m$
orthogonal matrices. We denote by $C_b^2$ (or $C_p^2$) the set of twice
continuously differentiable functions whose derivatives up to order two
are bounded (or have polynomial growth).  We use $\bm z\in\R^m$ for a
deterministic variable and $\bm Z$ for a standard Gaussian random vector
in $\R^m$. Since BB usually uses $m$ to be a power of
two, we define $\mathcal M:=\{2^J:J\in\N_0\}$. For BB, the limit
$m\to\infty$ and the phrase ``for all sufficiently large $m$'' refer to
$m\in\mathcal M$.
We call $\mathscr G$ a refined
time grid when $m$ is large, and we study refined time grids through the
limit $m$ tends to infinity.

\subsection{The EM integrand and the assumptions}\label{sec:em-integrand}
Throughout, $d=1$, so $W$ is a scalar Brownian motion with
completed natural filtration $(\cF_t^W)_{t\in[0,T]}$. The EM scheme on $\mathscr G$ is
\begin{equation}\label{eq:em}
\begin{aligned}
 \widetilde X_{t_{i+1}}(\bm z)
 &=\widetilde X_{t_i}(\bm z)
   +b(t_i,\widetilde X_{t_i}(\bm z))\Delta t+\sigma(t_i,\widetilde X_{t_i}(\bm z))\sqrt{\Delta t}\,z_{i+1},
\end{aligned}
\end{equation}
where $\widetilde X_{t_0}(\bm z)=x_0$. Let $Z_i:=(W_{t_i}-W_{t_{i-1}})/\sqrt{\Delta t}$, then the coordinates of $\bm Z=(Z_1,\ldots,Z_m)$ are independent standard Gaussian variables, and $\widetilde X_{t_m}(\bm Z)$ is the EM approximation of $X_T$ the terminal value of the solution of the SDE \eqref{eq:intro-sde}. Set
\begin{equation}\label{eq:em-integrand}
 F^{(m)}(\bm z):=f(\widetilde X_{t_m}(\bm z)),\qquad F:=f(X_T).
\end{equation}
The expectation $\E[f(X_T)]$ is approximated by $\E[F^{(m)}(\bm Z)]$, which can be written as
\begin{equation}\label{eq:em-integral}
 \E[F^{(m)}(\bm Z)]=\int_{\R^m}F^{(m)}(\bm z)\varphi_m(\bm z)\,\dd\bm z
 =\int_{(0,1)^m}F^{(m)}(\Phi^{-1}(\bm u))\,\dd\bm u,
\end{equation}
where $\varphi_m$ is the $m$-dimensional standard Gaussian density and $\Phi^{-1}$ is
the standard Gaussian quantile function, applied componentwise.
Throughout, we assume $\Var(F)>0$. We state several assumptions below.

\begin{assumption}\label[assumption]{ass:l2}
The variables $F^{(m)}(\bm Z)$ are $\cF_T^W$-measurable and converge to $F$ in
$L^2(\Omega)$.
\end{assumption}

Under \cref{ass:l2},
$\lim_{m\to\infty}\Var(F^{(m)}(\bm Z))=\Var(F)>0$, so $\Var(F^{(m)}(\bm Z))>0$ for all
sufficiently large $m$.

\begin{assumption}\label[assumption]{ass:d12}
\Cref{ass:l2} holds, and $F^{(m)}(\bm Z)\to F$ in the Malliavin Sobolev space
$\mathbb D^{1,2}$, defined in \cref{sec:mean-superposition}.
\end{assumption}

\begin{assumption}\label[assumption]{ass:smooth}
The coefficients $b,\sigma$ in SDE \eqref{eq:intro-sde} belong to
$C_b^2([0,T]\times\R)$, and the function $f \in C_p^2(\R)$.
\end{assumption}

By equations~(4.3)--(4.4) of
\cite[Proposition~4.2]{OuyangWang2026submitted}, \cref{ass:l2,ass:smooth}
imply \cref{ass:d12}.

\Cref{ass:l2} is weak. It allows discontinuous payoffs,
such as the digital option in \cref{sec:digital-option}, and it is all
we need for the results on the truncation dimension and the limits of the 
superposition dimensions. \Cref{ass:d12} is needed for the results on the mean
dimension, since the limiting mean dimension involves the Malliavin derivative of $ F$;
see \eqref{eq:rw-mean-definition}. \Cref{ass:smooth} is a simple
sufficient condition on $b$, $\sigma$, and $f$. Besides implying
\cref{ass:d12}, it gives bounds on the second-order Malliavin
derivatives of $F^{(m)}(\bm Z)$ that are uniform in $m$. We use these bounds to
compare the mean and superposition dimensions on a fixed grid $m$
(\cref{thm:mean-near-max,prop:superposition-comparison}).

\subsection{Random walk, Brownian bridge, and PCA}
For an arbitrary $m\times m$ orthogonal matrix $A\in\Orth(m)$, we have
\begin{equation}\label{eq:rotated-integrand}
 (F^{(m)}\circ A)(\bm z)=f(\widetilde X_{t_m}(A\bm z)), \quad (F^{(m)}\circ A)(A^{\top}\bm Z) = F^{(m)}(\bm Z).
\end{equation}
Since $A$ is orthogonal, $A^\top\bm Z$ is again a vector of independent standard Gaussian variables, so $\E[(F^{(m)}\circ A)(\bm Z)]=\E[F^{(m)}(\bm Z)]$.
The random walk (RW) construction corresponds to $A=I_m$.

Define $W(h):=\int_0^T h(t)\,\dd W_t$ for $h\in\mathbb H$. For
$1\le j\le m$ and a given $A\in\Orth(m)$, define
\begin{equation}\label{eq:construction-directions}
 h_{j,m}^A(t):=\frac1{\sqrt{\Delta t}}
       \sum_{i=1}^m(A)_{ij}\ind_{(t_{i-1},t_i]}(t),\qquad t\in(0,T).
\end{equation}
The functions $(h_{j,m}^A)_{j=1}^m$ form an orthonormal basis of the
subspace of functions in $\mathbb H$ that are constant on each
interval $(t_{i-1},t_i]$ of $\mathscr G$, and $W(h_{j,m}^A)=(A^\top\bm Z)_j$ (the $j$-th component of $A^{\top}\bm Z$).
Thus the $j$-th input of $F^{(m)}\circ A$ is $W(h_{j,m}^A)$, and
\[
 W_{t_i}=\sum_{j=1}^mW(h_{j,m}^A)\int_0^{t_i}h_{j,m}^A(s)\,\dd s,
 \qquad 0\le i\le m.
\]
Hence $h_{j,m}^A$ describes how the $j$-th input contributes the Brownian
path. We call $h_{j,m}^{A}$ the $j$-th direction function of $A$.

To study refined time grids, with a slight abuse of notation we
still write $A\in\Orth(m)$ for the matrix at grid size $m$ when $m$
varies, suppressing its dependence on $m$. For each fixed $j$, we define
$h_j^A$ as the limit of $h_{j,m}^A$ in $\mathbb H$ as $m\to\infty$, whenever this limit exists.
The BB and PCA constructions below have such limits. Since $h_j^A$ does not
depend on $m$, it describes how the $j$-th input contributes the Brownian
path on all refined time grids.

For the BB construction~\cite[Section~3.1.1]{glasserman2004}, let $m=2^J\in\mathcal M$. Define $W_0(\bm z):=0$ and
$W_T(\bm z):=\sqrt T\,z_1$, and generate the dyadic midpoints by
\[
 W_{(a+b)/2}(\bm z):=\frac{W_a(\bm z)+W_b(\bm z)}2
                  +\frac{\sqrt{b-a}}2\,z_{2^\ell+k+1},
 \qquad [a,b]=[kT/2^\ell,(k+1)T/2^\ell],
\]
in increasing order of $\ell=0,\ldots,J-1$ and then
$k=0,\ldots,2^\ell-1$. The values $W_{t_i}(\bm z)$ are linear in
$\bm z$, so this construction determines a unique matrix
$\mathsf B_m\in\R^{m\times m}$ such that
\begin{equation}\label{eq:bb-map}
 \mathsf B_m\bm z=
 \frac1{\sqrt{\Delta t}}
 \bigl(W_{t_i}(\bm z)-W_{t_{i-1}}(\bm z)\bigr)_{i=1}^m.
\end{equation}
The explicit entries of $\mathsf B_m$ are given in \eqref{eq:bb-columns}
in \cref{app:constructions}.
Define the Haar functions
\begin{equation}\label{eq:bb-haar}
 h_1^{\mathsf B}:=T^{-1/2},\qquad
 h_{2^\ell+k+1}^{\mathsf B}
 :=\sqrt{\frac{2^\ell}{T}}
 \left(\ind_{(a,(a+b)/2]}-\ind_{((a+b)/2,b]}\right),
\end{equation}
where $\ell=0,1,\ldots$, $k=0,\ldots,2^\ell-1$, and $a,b$ are as above.
\begin{lemma}\label{lem:bb-directions}
For every $m=2^J\in\mathcal M$, the matrix $\mathsf B_m$ defined by
\eqref{eq:bb-map} belongs to $\Orth(m)$, and
$h_{j,m}^{\mathsf B}=h_j^{\mathsf B}$ for $1\le j\le m$.
The functions $(h_j^{\mathsf B})_{j\ge1}$ form a complete orthonormal
basis of $\mathbb H$.
\end{lemma}
The proof is given in \cref{app:constructions}. Substituting $\mathsf B_m\bm z$ for the input vector $\bm z$ in
\eqref{eq:em} gives the BB implementation of the EM scheme.

For the PCA construction~\cite[Section~3.1.1]{glasserman2004}, denote by $\Sigma_m$ the covariance matrix of
$(W_{t_1},\ldots,W_{t_m})$, with entries $\min(t_i,t_j)$. Since
$(W_{t_1},\ldots,W_{t_m})^\top=L_m\bm Z$, where $L_m$ is the lower
triangular matrix with all entries on and below the diagonal equal to
$\sqrt{\Delta t}$, we have $\Sigma_m=L_mL_m^\top$. Write $\Sigma_m=V_m\Lambda_m V_m^\top$, ordering the
eigenvalues in decreasing order and choosing each eigenvector with
positive first component. The PCA construction sets $(W_{t_1}(\bm z),\ldots,W_{t_m}(\bm z))^\top:=V_m\Lambda_m^{1/2}\bm z$ with $W_{t_0}(\bm z):=0$. Its standardized increments $\mathsf P_m\bm z:=(\Delta t)^{-1/2}(W_{t_i}(\bm z)-W_{t_{i-1}}(\bm z))_{i=1}^m$ satisfy $L_m\mathsf P_m\bm z=V_m\Lambda_m^{1/2}\bm z$, so
\begin{equation}\label{eq:pca-factor}
 \mathsf P_m=L_m^{-1}V_m\Lambda_m^{1/2}.
\end{equation}
We have the following lemma.
\begin{lemma}\label{lem:pca-directions}
For every $m\in\N$, the matrix $\mathsf P_m$ defined by
\eqref{eq:pca-factor} belongs to $\Orth(m)$. For each fixed $j\in\N$,
as $m\to\infty$ with $m\ge j$,
\begin{equation}\label{eq:pca-limit}
 h_{j,m}^{\mathsf P}\longrightarrow h_j^{\mathsf P}\quad\text{in }\mathbb H,
 \qquad h_j^{\mathsf P}(t):=\sqrt{\frac2T}
             \cos\!\left((j-\tfrac12)\frac{\pi t}{T}\right).
\end{equation}
The functions $(h_j^{\mathsf P})_{j\ge1}$ form a complete orthonormal
basis of $\mathbb H$.
\end{lemma}
The proof is given in \cref{app:constructions}.
Substituting $\mathsf P_m\bm z$ for the input vector $\bm z$ in \eqref{eq:em}
gives the PCA implementation of the EM scheme.
In the sequel, $\mathsf Q\in\{\mathsf B,\mathsf P\}$ labels the BB or PCA
construction. Its finite-grid matrix is $\mathsf Q_m$, and
$h_{j,m}^{\mathsf Q}$ and $h_j^{\mathsf Q}$ denote its direction functions
and their limits, respectively.

\subsection{Effective dimensions}
For a given $A\in\Orth(m)$, set $G:=F^{(m)}\circ A$. We introduce the
analysis of variance (ANOVA) decomposition under the standard Gaussian
measure \cite{kuo2010Decompositions}. For such functions, $\E[G]$ and
$\Var(G)$ denote $\E[G(\bm Z)]$ and $\Var(G(\bm Z))$; in particular,
$\Var(G)=\Var(F^{(m)}(\bm Z))$. For $1\le j\le m$, define $ P_jG(\bm z):=\int_\R
 G(z_1,\ldots,z_{j-1},x,z_{j+1},\ldots,z_m)\varphi_1(x)\,\dd x.$
This operator integrates out the $j$-th variable. For $u\subseteq\{1,\ldots,m\}$, the
ANOVA component of $G$ is
$G_u:=\prod_{j\in u}(\mathrm{Id}-P_j)\prod_{j\notin u}P_j\,G$, where
$\mathrm{Id}$ is the identity operator, and
$G=\sum_{u\subseteq\{1,\ldots,m\}}G_u$. Here $G_\emptyset=\E[G]$, and
each $G_u$ depends only on the coordinates in $u$ and has zero Gaussian
integral in each of them. Orthogonality gives
$\Var(G)=\sum_{u\ne\emptyset}\Var(G_u)$. Define the sum of the variances
of the ANOVA components of order $k$ as
\begin{equation}\label{eq:anova-masses}
V_k^{(m)}(A):=\sum_{|u|=k}\Var(G_u),\qquad k=1,\ldots,m.
\end{equation}

For $\varepsilon\in(0,1)$ and $\Var(G)>0$, the mean and
superposition dimensions of $G$ are defined as
\cite{caflisch1997Valuation,liu2006MeanDimension}
\begin{align}
 d_{\mean}^{(m)}(A)&:=\frac1{\Var(G)}\sum_{k=1}^m kV_k^{(m)}(A),\label{eq:mean-def}\\
 d_{\supdim}^{(m)}(\varepsilon;A)
 &:=\min\{s\in\{1,\ldots,m\}:\sum_{k=1}^sV_k^{(m)}(A)\ge(1-\varepsilon)\Var(G)\}.
 \label{eq:sup-def}
\end{align}
For the first $s$ coordinates, define
\begin{equation}\label{eq:trunc-residual}
\begin{aligned}
 \cR_{s,m}(A)&:=
 \E\Bigl[\bigl(G(\bm Z)-\E[G(\bm Z)\mid Z_1,\ldots,Z_s]\bigr)^2\Bigr]\\
 &=\E\Bigl[\Bigl(G(\bm Z)-\sum_{u\subseteq\{1,\ldots,s\}}G_u(\bm Z)\Bigr)^2\Bigr].
\end{aligned}
\end{equation}
For $s=0$, the conditional expectation involved is $\E[G]$. Conditioning on
$Z_1,\ldots,Z_s$ integrates out the last $m-s$ inputs, leaving precisely
the ANOVA components indexed by subsets of $\{1,\ldots,s\}$.
Also, $F^{(m)}(\bm Z)=G(A^\top\bm Z)$ and
$W(h_{j,m}^A)=(A^\top\bm Z)_j$. Since $A^\top\bm Z$ is standard Gaussian,
the same residual can be written as
\[
 \cR_{s,m}(A)=\E\Bigl[\bigl(F^{(m)}(\bm Z)-
 \E[F^{(m)}(\bm Z)\mid W(h_{1,m}^A),\ldots,W(h_{s,m}^A)]\bigr)^2\Bigr].
\]
The truncation dimension of $G$ is defined as
\begin{equation}\label{eq:trunc-def}
 d_{\trdim}^{(m)}(\varepsilon;A)
 :=\min\{s\in\{1,\ldots,m\}:\cR_{s,m}(A)\le\varepsilon\Var(G)\}.
\end{equation}
Hence $d_{\trdim}^{(m)}(\varepsilon;A)$ is the smallest $s$ such that the
first $s$ inputs explain at least the fraction $1-\varepsilon$ of the
variance, i.e.,
$\sum_{\emptyset\ne u\subseteq\{1,\ldots,s\}}\Var(G_u)\ge(1-\varepsilon)\Var(G)$.
A small truncation dimension means that the leading inputs carry most of
the variance; this suits QMC, whose points are most uniform in their leading coordinates.  In contrast, a small superposition or mean dimension
does not require the important coordinates to occur early in the prescribed order.
For scrambled digital nets, the variance of the RQMC estimate is
bounded by a weighted sum of the ANOVA variances $\Var(G_u)$, where the
weights depend on the net and its randomization but not on $G$
\cite{Owen2023PracticalQMC,PanOwen2023Gain}.

\section{Truncation dimension}\label{sec:gaussian-projection}

We first show that BB reduces the truncation dimension of the EM
integrand; PCA does the same. For $\varepsilon\in(0,1)$, define
\begin{equation}\label{eq:crossing-times}
\begin{aligned}
 \tau_\varepsilon^-&:=\inf\{t\in[0,T]:
                   \E[\Var(F\mid\cF_t^W)]\le\varepsilon\Var(F)\},\\
 \tau_\varepsilon^+&:=\inf\{t\in[0,T]:
                   \E[\Var(F\mid\cF_t^W)]<\varepsilon\Var(F)\}.
\end{aligned}
\end{equation}

\begin{theorem}\label{thm:truncation-dichotomy}
Assume \cref{ass:l2} and fix $\varepsilon\in(0,1)$.
\begin{enumerate}[label=(\arabic*)]
\item If the Brownian motion is constructed by RW, i.e., $A=I_m$, then
$0<\tau_\varepsilon^-\le\tau_\varepsilon^+<T$ and
\begin{equation}\label{eq:dichotomy-rw}
 \frac{\tau_\varepsilon^-}{T}
 \le\liminf_{m\to\infty}\frac{d_{\trdim}^{(m)}(\varepsilon;I_m)}m
 \le\limsup_{m\to\infty}\frac{d_{\trdim}^{(m)}(\varepsilon;I_m)}m
 \le\frac{\tau_\varepsilon^+}{T}.
\end{equation}
If $\E[\Var(F\mid\cF_t^W)]=\varepsilon\Var(F)$ for exactly one
$t\in[0,T]$, denoted by $\tau_\varepsilon$, then
\begin{equation}\label{eq:rw-exact-fraction}
 \lim_{m\to\infty}\frac{d_{\trdim}^{(m)}(\varepsilon;I_m)}m
 =\frac{\tau_\varepsilon}{T}.
\end{equation}
\item If the Brownian motion is constructed by BB or PCA, i.e.,
$A=\mathsf Q_m$ with $\mathsf Q\in\{\mathsf B,\mathsf P\}$, then there exists
$C_\varepsilon\ge1$, independent of $m$, such that, for all
sufficiently large $m$,
\begin{equation}\label{eq:dichotomy-bb}
 d_{\trdim}^{(m)}(\varepsilon;\mathsf Q_m)\le C_\varepsilon.
\end{equation}
\end{enumerate}
\end{theorem}

\Cref{thm:truncation-dichotomy} indicates that the RW truncation dimension
grows linearly with $m$, while under BB and PCA the truncation dimension
is bounded in $m$.
To prove \cref{thm:truncation-dichotomy}, we establish two lemmas:
\cref{lem:fixed-direction-truncation} for the BB and PCA bound in the
second part of \cref{thm:truncation-dichotomy}, and \cref{thm:rw-profile}
for the RW limit in the first part of \cref{thm:truncation-dichotomy}.

\begin{lemma}\label{lem:fixed-direction-truncation}
Suppose \cref{ass:l2} holds. Let $\mathcal N\subseteq\N$
be infinite and $A\in\Orth(m)$ for $m\in\mathcal N$. Let $(h_j^A)_{j\ge1}$ be a complete
orthonormal basis of $\mathbb H$, and suppose $\lim_{m\to\infty}\|h_{j,m}^A-h_j^A\|_{\mathbb H}=0$ for each fixed $j$,
where $m\to\infty$ along $\mathcal N$. For every
$\varepsilon\in(0,1)$, there exists $C_\varepsilon\ge1$, independent of
$m$, such that $d_{\trdim}^{(m)}(\varepsilon;A)\le C_\varepsilon$ for all
sufficiently large $m\in\mathcal N$.
\end{lemma}

\begin{proof}
By completeness and the Wiener isometry~\cite[Section~1.1]{nualart2006Malliavin}, every $W_t$ is an $L^2$ limit
of linear combinations of $W(h_j^A)$. Conversely, each $W(h_j^A)$ is
$\cF_T^W$-measurable. Thus the completion of
$\sigma(W(h_j^A):j\ge1)$ is $\cF_T^W$, and martingale convergence~\cite[Chapter~5]{Durrett2010} gives $\E[F\mid W(h_1^A),\ldots,W(h_s^A)]\to F$ in $L^2$ as $s\to\infty$.
Smooth functions of compact support are dense in finite dimensional
Gaussian $L^2$. Hence there are an $s$ and a bounded Lipschitz
$g:\R^s\to\R$ such that $G:=g(W(h_1^A),\ldots,W(h_s^A))$ satisfies $\|F-G\|_2^2<\varepsilon\Var(F)/4$.
Define $G_m:=g(W(h_{1,m}^A),\ldots,W(h_{s,m}^A))$. Lipschitz
continuity and the Wiener isometry give $\lim_{m\to\infty}\|G_m-G\|_2^2=0$.
Since $G_m$ depends only on the first $s$ construction coordinates,
\[
 \cR_{s,m}(A)\le\|F^{(m)}(\bm Z)-G_m\|_2^2,
 \qquad
 \limsup_{m\to\infty}\cR_{s,m}(A)
 \le\|F-G\|_2^2<\varepsilon\Var(F)/4.
\]
Since $\lim_{m\to\infty}\Var(F^{(m)}(\bm Z))=\Var(F)>0$, we obtain
$\cR_{s,m}(A)<\varepsilon\Var(F^{(m)}(\bm Z))$ for all sufficiently large
$m\in\mathcal N$.
\end{proof}

For the RW case, we use the Brownian martingale representation~\cite[Theorem~3.4.15]{karatzas1991brownian}
$F=\E[F]+\int_0^T\phi_u\,\dd W_u$, with
$\E\int_0^T\phi_u^2\,\dd u<\infty$. For $0\le t\le T$,
\begin{equation}\label{eq:rw-profile}
 \|F-\E[F\mid\cF_t^W]\|_2^2
 =\E[\Var(F\mid\cF_t^W)]
 =\E\int_t^T\phi_u^2\,\dd u.
\end{equation}
The quantity in \eqref{eq:rw-profile} is continuous and nonincreasing
in $t$, with values $\Var(F)$ at $t=0$ and $0$ at $t=T$.

\begin{lemma}\label{thm:rw-profile}
Assume \cref{ass:l2}. Let $s_m$ be integers with $0\le s_m\le m$ and
$\lim_{m\to\infty}s_m/m=\rho\in[0,1]$. Then
\begin{equation}\label{eq:rw-profile-limit}
 \lim_{m\to\infty}\cR_{s_m,m}(I_m)=\E[\Var(F\mid\cF_{\rho T}^W)].
\end{equation}
\end{lemma}

\begin{proof}
Define $t:=\rho T$ and
$\mathcal G_m:=\sigma(W_{t_1},\ldots,W_{t_{s_m}})$, completed modulo
null sets. This is the field generated by the first $s_m$ RW inputs.
Suppose first that $0<t<T$, and fix $0<a<t<b<T$.
Eventually $a<t_{s_m}<b$, so $\mathcal G_m\subseteq\cF_b^W$ and
\[
\begin{gathered}
 \cR_{s_m,m}(I_m)
 \ge\|F^{(m)}(\bm Z)-\E[F^{(m)}(\bm Z)\mid\cF_b^W]\|_2^2,\\
 \lim_{m\to\infty}\|F^{(m)}(\bm Z)-\E[F^{(m)}(\bm Z)\mid\cF_b^W]\|_2^2=\E[\Var(F\mid\cF_b^W)].
\end{gathered}
\]
For an upper bound, fix $\eta>0$. Bounded Lipschitz functions of
finitely many values of $W$ are dense in $L^2(\cF_a^W)$.
Choose $G:=g(W_{u_1},\ldots,W_{u_r})$, with $0\le u_j\le a$, such that
$\|\E[F\mid\cF_a^W]-G\|_2^2<\eta$.
Orthogonality gives $\|F-G\|_2^2<\E[\Var(F\mid\cF_a^W)]+\eta$.
Define $u_{j,m}:=\Delta t\lfloor u_j/\Delta t\rfloor$ and
$G_m:=g(W_{u_{1,m}},\ldots,W_{u_{r,m}})$.
Then $G_m$ is $\mathcal G_m$-measurable for large $m$. By Lipschitz
continuity and the Wiener isometry, $\lim_{m\to\infty}\|G_m-G\|_2^2=0$.
Therefore,
\[
 \limsup_{m\to\infty}\cR_{s_m,m}(I_m)
 \le\lim_{m\to\infty}\|F^{(m)}(\bm Z)-G_m\|_2^2
 =\|F-G\|_2^2<\E[\Var(F\mid\cF_a^W)]+\eta.
\]
Let $\eta\downarrow0$, $a\uparrow t$, and $b\downarrow t$, and use
continuity of the expectation in \eqref{eq:rw-profile}. For $t=0$, the same lower bound for any $b>0$,
together with $\cR_{s_m,m}(I_m)\le\Var(F^{(m)}(\bm Z))$, proves the claim.
For $t=T$, the upper bound for any $a<T$ and
$\cR_{s_m,m}(I_m)\ge0$ suffice.
\end{proof}

\begin{proof}[Proof of \cref{thm:truncation-dichotomy}]
The continuity and endpoint values in \eqref{eq:rw-profile} imply
$0<\tau_\varepsilon^-\le\tau_\varepsilon^+<T$.
Fix $0<t<\tau_\varepsilon^-$ and define
$s_m:=\lfloor mt/T\rfloor$. By \cref{thm:rw-profile},
$\lim_{m\to\infty}\cR_{s_m,m}(I_m)=\E[\Var(F\mid\cF_t^W)]>\varepsilon\Var(F)$.
Since $\lim_{m\to\infty}\Var(F^{(m)}(\bm Z))=\Var(F)$, eventually
$\cR_{s_m,m}(I_m)>\varepsilon\Var(F^{(m)}(\bm Z))$, and thus
$d_{\trdim}^{(m)}(\varepsilon;I_m)>s_m$.
The lower limit in \eqref{eq:dichotomy-rw} is at least $t/T$.
Let $t\uparrow\tau_\varepsilon^-$.
For $\tau_\varepsilon^+<t<T$ and
$s_m:=\lceil mt/T\rceil$, \cref{thm:rw-profile} gives
$\lim_{m\to\infty}\cR_{s_m,m}(I_m)=\E[\Var(F\mid\cF_t^W)]<\varepsilon\Var(F)$.
Eventually $d_{\trdim}^{(m)}(\varepsilon;I_m)\le s_m$.
Letting $t\downarrow\tau_\varepsilon^+$ proves the upper bound.
The times at which $\E[\Var(F\mid\cF_t^W)]=\varepsilon\Var(F)$
form the closed interval
$[\tau_\varepsilon^-,\tau_\varepsilon^+]$, which is a singleton under the uniqueness condition. Thus
\eqref{eq:rw-exact-fraction} follows.
The desired result follows from \cref{lem:bb-directions,lem:pca-directions}, and
\cref{lem:fixed-direction-truncation}.
\end{proof}

\section{Mean dimension}\label{sec:mean-superposition}

In this section, we compare the mean dimensions under BB, PCA
and RW through Hermite and Wiener chaos expansions.
We use the normalized Hermite polynomials~\cite[Section~1.1]{nualart2006Malliavin}
\[
 H_n(x):=\frac{(-1)^n}{n!}e^{x^2/2}
          \frac{\dd^n}{\dd x^n}e^{-x^2/2},
 \qquad \E[H_n(Z)^2]=\frac1{n!},\qquad Z\sim N(0,1).
\]
For $\alpha\in\N_0^m$, define $H_\alpha(\bm z):=\prod_jH_{\alpha_j}(z_j)$,
$|\alpha|:=\sum_j\alpha_j$, $\alpha!:=\prod_j\alpha_j!$, and
$\supp(\alpha):=\{j:\alpha_j>0\}$. For $G=F^{(m)}\circ A$,
\begin{equation}\label{eq:hermite-expansion}
\begin{aligned}
 G&=\sum_{\alpha\in\N_0^m}
       \alpha!\,\E[G(\bm Z)H_\alpha(\bm Z)]H_\alpha\\
  &=\sum_{\alpha\in\N_0^m}
       \operatorname{sgn}\!\bigl(\E[G(\bm Z)H_\alpha(\bm Z)]\bigr)
       \sqrt{\alpha!\,w_{\alpha,m}(A)}H_\alpha,
\end{aligned}
\end{equation}
where $w_{\alpha,m}(A):=\alpha!\,|\E[G(\bm Z)H_\alpha(\bm Z)]|^2$ and $\operatorname{sgn}$ denotes the sign function, with $\operatorname{sgn}(0)=0$.

Each Hermite term belongs to the ANOVA component indexed by its
support~\cite{OuyangWang2026submitted}. For each nonempty $u$, Parseval's
identity yields $\Var(G_u)=\sum_{\supp(\alpha)=u}w_{\alpha,m}(A)$. Thus
\begin{equation}\label{eq:anova-hermite}
 V_k^{(m)}(A)=\sum_{|\supp(\alpha)|=k}w_{\alpha,m}(A),
 \quad\text{and}\quad
 \sum_{k=1}^m kV_k^{(m)}(A)=\sum_{\alpha\ne0}|\supp(\alpha)|w_{\alpha,m}(A).
\end{equation}

To describe the limits as $m\to\infty$, we use the Wiener chaos
expansion of $F$; see, e.g., \cite[Section~1.1]{nualart2006Malliavin}. Denote by $\mathcal I_n$ the $n$-th multiple Wiener integral on $\mathbb H$. Write
\begin{equation}\label{eq:limit-chaos-expansion}
 F-\E[F]=\sum_{n=1}^\infty \mathcal I_n(f_n),\qquad
 V_n^{(\infty)}:=n!\norm{f_n}_{\mathbb H^{\otimes n}}^2,\qquad
 \Var(F)=\sum_{n=1}^\infty V_n^{(\infty)},
\end{equation}
where $f_n\in\mathbb H^{\otimes n}$ is symmetric.
For $\mathsf Q\in\{\mathsf B,\mathsf P\}$, let $(h_j^{\mathsf Q})_{j\ge1}$
be the basis in \eqref{eq:bb-haar} or \eqref{eq:pca-limit}.
For $\bm j=(j_1,\ldots,j_n)\in\N^n$, denote
$\nu(\bm j):=|\{j_1,\ldots,j_n\}|$. Define
\begin{equation}\label{eq:kernel-basis-coefficients}
\begin{aligned}
 \widehat f_n^{\mathsf Q}(\bm j)
 &:=\inner{f_n}{h_{j_1}^{\mathsf Q}\otimes\cdots
                    \otimes h_{j_n}^{\mathsf Q}}_{\mathbb H^{\otimes n}}\\
 &=\int_{[0,T]^n}f_n(t_1,\ldots,t_n)
                  \prod_{\ell=1}^nh_{j_\ell}^{\mathsf Q}(t_\ell)
                  \,\dd t_1\cdots\dd t_n.
\end{aligned}
\end{equation}

We denote by $D$ the
Malliavin derivative with respect to $W$ and, for $k=1,2$, by
$\mathbb D^{k,2}$ the closure of the smooth cylindrical random variables
under the norm
$\|F\|_{k,2}:=(\E|F|^2+\sum_{i=1}^k\E\norm{D^iF}_{\mathbb H^{\otimes i}}^2)^{1/2}$;
see \cite[Section~1.2]{nualart2006Malliavin}.
Under \cref{ass:l2}, for $F\in\mathbb D^{1,2}$, define 
the limiting mean dimensions for construction $\mathsf Q$ and for RW, respectively, by
\begin{align}
 d_{\mean}^{(\infty)}(\mathsf Q)&:=
 \frac1{\Var(F)}\sum_{n=1}^\infty n!
       \sum_{\bm j\in\N^n}\nu(\bm j)
                         |\widehat f_n^{\mathsf Q}(\bm j)|^2,
 \label{eq:basis-mean-definition}\\
 d_{\mean}^{(\infty)}(\RW)
 &:=\frac1{\Var(F)}\sum_{n=1}^\infty nV_n^{(\infty)}
 =\frac{\E\norm{DF}_{\mathbb H}^2}{\Var(F)}.
 \label{eq:rw-mean-definition}
\end{align}

\begin{theorem}\label{thm:basis-dimension-limits}\label{prop:mean-limit-comparison}
Assume \cref{ass:d12}. We have
\begin{equation}\label{eq:rw-mean-limit}
 \lim_{m\to\infty}d_{\mean}^{(m)}(I_m)=d_{\mean}^{(\infty)}(\RW).
\end{equation}
For $\mathsf Q\in\{\mathsf B,\mathsf P\}$, we have
\begin{equation}\label{eq:basis-mean-limit}
 \lim_{m\to\infty}d_{\mean}^{(m)}(\mathsf Q_m)
 =d_{\mean}^{(\infty)}(\mathsf Q)\le d_{\mean}^{(\infty)}(\RW).
\end{equation}
Moreover,
\begin{equation}\label{eq:limiting-mean-gap}
 d_{\mean}^{(\infty)}(\RW)-d_{\mean}^{(\infty)}(\mathsf Q)
 =\frac1{\Var(F)}\sum_{n=1}^\infty n!
       \sum_{\bm j\in\N^n}(n-\nu(\bm j))
                  |\widehat f_n^{\mathsf Q}(\bm j)|^2\ge0.
\end{equation}
\end{theorem}

\begin{proof}
By \cref{lem:bb-directions,lem:pca-directions}, $(h_j^{\mathsf Q})_{j\ge1}$ is a complete
orthonormal basis of $\mathbb H$, and $h_{j,m}^{\mathsf Q}\to h_j^{\mathsf Q}$
in $\mathbb H$ for each fixed $j$. Here $\alpha$ ranges over finitely supported
sequences of nonnegative integers. Define
$\Psi_\alpha:=\sqrt{\alpha!}\prod_{j\ge1}H_{\alpha_j}(W(h_j^{\mathsf Q}))$
and $a_\alpha:=\E[F\Psi_\alpha]$.
The $\Psi_\alpha$ form an orthonormal basis of $L^2(\cF_T^W)$.
For $\supp(\alpha)\subseteq\{1,\ldots,m\}$, define $\Psi_{\alpha,m}$
by replacing $h_j^{\mathsf Q}$ with $h_{j,m}^{\mathsf Q}$ in $\Psi_\alpha$.
Define $a_{\alpha,m}:=\E[F^{(m)}(\bm Z)\Psi_{\alpha,m}]$ for these $\alpha$ and
$a_{\alpha,m}:=0$ otherwise.

For each fixed $\alpha$, the Wiener isometry gives convergence of the
Gaussian coordinates in $\Psi_{\alpha,m}$. Their moments of every fixed
order are uniformly bounded, so H\"older's inequality gives
$\Psi_{\alpha,m}\to\Psi_\alpha$ in $L^2$. Under \cref{ass:l2},
$\lim_{m\to\infty}a_{\alpha,m}=a_\alpha$, and Parseval's identity gives
$\sum_\alpha|a_{\alpha,m}|^2=\E[F^{(m)}(\bm Z)^2]$, whose limit is
$\E[F^2]=\sum_\alpha|a_\alpha|^2$.
Pointwise convergence and bounded norms give weak convergence in
$\ell^2$. Convergence of the norms gives strong convergence, and
Cauchy--Schwarz yields
$\lim_{m\to\infty}\sum_\alpha\bigl||a_{\alpha,m}|^2-|a_\alpha|^2\bigr|=0$.

For $|\alpha|=n$, choose a tuple $\bm j$ with multiplicities $\alpha$.
The multiple-integral Hermite identity~\cite[Proposition~1.1.4]{nualart2006Malliavin} gives
$a_\alpha=n!\widehat f_n^{\mathsf Q}(\bm j)/\sqrt{\alpha!}$.
There are $n!/\alpha!$ ordered tuples with these multiplicities, so
\[
 |a_\alpha|^2
 =n!\sum_{\substack{\bm j\in\N^n\\
                    \text{multiplicities of }\bm j=\alpha}}
              |\widehat f_n^{\mathsf Q}(\bm j)|^2.
\]

By \cref{ass:d12} and the Hermite derivative identity~\cite[Section~1.2]{nualart2006Malliavin}, we have
$\sum_\alpha|\alpha||a_{\alpha,m}|^2=\E\norm{D(F^{(m)}(\bm Z))}_{\mathbb H}^2$,
which has limit $\E\norm{DF}_{\mathbb H}^2=\sum_\alpha|\alpha||a_\alpha|^2$.
Applying the preceding $\ell^2$ argument to
$(\sqrt{|\alpha|}a_{\alpha,m})_\alpha$ yields
\[
 \lim_{m\to\infty}\sum_\alpha|\alpha|
       \bigl||a_{\alpha,m}|^2-|a_\alpha|^2\bigr|=0.
\]
Since $|\supp(\alpha)|\le|\alpha|$, \eqref{eq:anova-hermite} and
the coefficient identity above give
\[
 \lim_{m\to\infty}\sum_{k=1}^m kV_k^{(m)}(\mathsf Q_m)
 =\sum_{n=1}^\infty n!\sum_{\bm j\in\N^n}
       \nu(\bm j)|\widehat f_n^{\mathsf Q}(\bm j)|^2.
\]
Division by $\Var(F^{(m)}(\bm Z))$, whose limit is $\Var(F)>0$, proves
\eqref{eq:basis-mean-limit}. The RW limit \eqref{eq:rw-mean-limit}
follows from \cite[Theorem~4.12]{OuyangWang2026submitted}.
By Parseval's identity,
$n!\sum_{\bm j\in\N^n}|\widehat f_n^{\mathsf Q}(\bm j)|^2
=V_n^{(\infty)}$. Subtracting \eqref{eq:basis-mean-definition} from
\eqref{eq:rw-mean-definition} proves \eqref{eq:limiting-mean-gap}.
\end{proof}

\Cref{thm:basis-dimension-limits} compares only the limits. It indicates that the limiting mean dimension under BB or PCA is not larger than that under RW. The next result bounds the mean dimension under any orthogonal construction by the RW mean dimension up to a term of order $1/m$, for each sufficiently large $m$.

\begin{theorem}\label{thm:mean-near-max}
Assume \cref{ass:l2,ass:smooth}. There exists $C\ge0$,
independent of $m$ and $A\in\Orth(m)$, such that, for all sufficiently
large $m$,
\begin{equation}\label{eq:mean-near-max}
 d_{\mean}^{(m)}(A)\le d_{\mean}^{(m)}(I_m)+\frac{C}{m}.
\end{equation}
\end{theorem}

\begin{proof}
Throughout this proof, $C$ denotes a generic constant independent of
$m$ and $A$, which may change from line to line.
The identity $H_n'=H_{n-1}$ and Hermite orthogonality~\cite[Section~1.1]{nualart2006Malliavin} give
\begin{equation}\label{eq:hermite-derivative-identities}
\begin{aligned}
 \E[(\partial_j(F^{(m)}\circ A)(\bm Z))^2]
 &=\sum_\alpha\alpha_jw_{\alpha,m}(A),\\
 \E[(\partial_{jj}(F^{(m)}\circ A)(\bm Z))^2]
 &=\sum_\alpha\alpha_j(\alpha_j-1)w_{\alpha,m}(A).
\end{aligned}
\end{equation}
The identities extend from polynomials by convergence in the
corresponding Gaussian Sobolev norms. Under \cref{ass:smooth}, the
derivative bounds below give the required integrability. Since
$\nabla(F^{(m)}\circ A)=A^\top(\nabla F^{(m)})\circ A$, orthogonality
and Gaussian invariance yield, for $  A\in\Orth(m)$, 
\begin{equation}\label{eq:Q-energy}
\begin{aligned}
 \sum_{\alpha\ne0}|\alpha|w_{\alpha,m}(A)
 =\E\left[\norm{\nabla(F^{(m)}\circ A)(\bm Z)}_2^2\right]=\E\left[\norm{\nabla F^{(m)}(\bm Z)}_2^2\right].
\end{aligned}
\end{equation}

Proposition~4.2 of \cite{OuyangWang2026submitted}, with $K=1$,
gives $\norm{D_{t_j,t_j}^2(F^{(m)}(\bm Z))}_2\le C$ uniformly in $m$ and $j$.
Estimate~(4.5) includes repeated indices. Here the Malliavin derivatives of $F^{(m)}(\bm Z)$ are constant
on each interval $(t_{i-1},t_i]$ of $\mathscr G$, and $t_j$ denotes the representative on
$(t_{j-1},t_j]$. For $f\in C_p^2$, the chain rule~\cite[Section~1.2]{nualart2006Malliavin} gives
\[
 D_{t_j,t_j}^2(F^{(m)}(\bm Z))
 =f''(\wtX_{t_m})(D_{t_j}\wtX_{t_m})^2
   +f'(\wtX_{t_m})D_{t_j,t_j}^2\wtX_{t_m},
\]
and H\"older's inequality with the uniform state and derivative moments
in that proposition bounds both terms in $L^2$. The first derivative
is bounded in the same way. Its discrete scaling identity~(4.1) gives
$\partial_{jj}F^{(m)}(\bm Z)=\Delta t\,D_{t_j,t_j}^2(F^{(m)}(\bm Z))$.
For every integer $a\ge1$, $a-1\le a(a-1)/2$. Applying this to the
positive entries of $\alpha$ in \eqref{eq:anova-hermite} yields
\begin{equation}\label{eq:rw-collision-bound}
\begin{aligned}
 0\le\sum_{\alpha\ne0}(|\alpha|-|\supp(\alpha)|)w_{\alpha,m}(I_m)&\le\frac12\sum_{j=1}^m\E[(\partial_{jj}F^{(m)}(\bm Z))^2]\\
 &=\frac{(\Delta t)^2}{2}\sum_{j=1}^m
       \E[|D_{t_j,t_j}^2(F^{(m)}(\bm Z))|^2]\le C\Delta t.
\end{aligned}
\end{equation}

By \eqref{eq:anova-hermite}, \eqref{eq:Q-energy}, and
\eqref{eq:rw-collision-bound},
$\sum_{k=1}^m kV_k^{(m)}(A)\le\sum_{k=1}^m kV_k^{(m)}(I_m)+C\Delta t$.
By \cref{ass:l2}, $\Var(F^{(m)}(\bm Z))\ge\Var(F)/2$ for all sufficiently
large $m$. Dividing by $\Var(F^{(m)}(\bm Z))$ and using $\Delta t=T/m$ proves
\eqref{eq:mean-near-max}, after increasing $C$ if necessary.
\end{proof}

\Cref{thm:mean-near-max}
shows that, for every construction (i.e., an arbitrary orthogonal matrix $A\in\Orth(m)$), the excess of its mean
dimension over the RW mean dimension is at most $C/m$, which decreases at
the rate $1/m$. Hence, on refined grids, i.e., when $m$ is large, RW
has the largest mean dimension among all constructions, up to $C/m$.
 However, when \(m\) is not large, the constant \(C\) can be large compared with $m$, and BB may be worse than RW. For example, Papageorgiou~\cite{Papageorgiou2002} gave a
digital option for which QMC with BB was less accurate than with RW at $m=2,64,128$.
We revisit this example in \cref{sec:digital-option} by varying $m$.
The $L^2$ convergence of the payoff approximations allows us to apply
\cref{thm:truncation-dichotomy,thm:superposition-bounds}; its mean
dimensions and RQMC errors are compared numerically.

We next give the condition so that the inequality in \eqref{eq:basis-mean-limit}
is strict, i.e., the limiting mean dimension under BB or PCA is
strictly smaller than that under RW.

\begin{theorem}\label{thm:strict-mean-limit}
Assume \cref{ass:d12} holds. For $\mathsf Q\in\{\mathsf B,\mathsf P\}$, define
$\xi_j^{\mathsf Q}:=W(h_j^{\mathsf Q})$. Then
$d_{\mean}^{(\infty)}(\mathsf Q)<d_{\mean}^{(\infty)}(\RW)$ if and only if there exist $n\ge2$ and
$\bm j\in\N^n$ such that
\begin{equation}\label{eq:strict-kernel-condition}
 \nu(\bm j)<n,\qquad\widehat f_n^{\mathsf Q}(\bm j)\ne0.
\end{equation}
In this case, for all sufficiently large $m$, we have
\begin{equation}\label{eq:eventual-strict-mean}
 d_{\mean}^{(m)}(\mathsf Q_m)
 \le d_{\mean}^{(m)}(I_m)-\frac{d_{\mean}^{(\infty)}(\RW)-d_{\mean}^{(\infty)}(\mathsf Q)}2.
\end{equation}
Moreover,
\begin{equation}\label{eq:strict-second-order-bound}
 d_{\mean}^{(\infty)}(\RW)-d_{\mean}^{(\infty)}(\mathsf Q)
 \ge\frac1{2\Var(F)}\sum_{j=1}^\infty|\Cov(F,(\xi_j^{\mathsf Q})^2)|^2.
\end{equation}
If $F\in\mathbb D^{2,2}$, then
\begin{equation}\label{eq:strict-directional-test}
 \Cov(F,(\xi_j^{\mathsf Q})^2)=\E[D_{h_j^{\mathsf Q}}^2F],
 \qquad
 D_h^2F:=\inner{D^2F}{h\otimes h}_{\mathbb H^{\otimes2}}.
\end{equation}
\end{theorem}

\begin{proof}
The nonnegative terms in \eqref{eq:limiting-mean-gap} give the equivalence.
Then \eqref{eq:basis-mean-limit} and \eqref{eq:rw-mean-limit} imply
\eqref{eq:eventual-strict-mean}. Moreover,
$(\xi_j^{\mathsf Q})^2-1=\mathcal I_2((h_j^{\mathsf Q})^{\otimes2})$, so
$\Cov(F,(\xi_j^{\mathsf Q})^2)=\E[F((\xi_j^{\mathsf Q})^2-1)]
=2\inner{f_2}{(h_j^{\mathsf Q})^{\otimes2}}=2\widehat f_2^{\mathsf Q}(j,j)$.
Retaining the terms $n=2$, $\bm j=(j,j)$ in
\eqref{eq:limiting-mean-gap} proves \eqref{eq:strict-second-order-bound}.
Two Gaussian integrations by parts~\cite[Section~1.2]{nualart2006Malliavin} give
\eqref{eq:strict-directional-test} for smooth cylindrical random variables.
Approximation in $\mathbb D^{2,2}$ extends it to $F$, since
$D_h^2$ is continuous in that norm and
$(\xi_j^{\mathsf Q})^2-1\in L^2$.
\end{proof}

The bound \eqref{eq:strict-second-order-bound} gives sufficient
conditions for strict inequality that are easy to check.
For BB, $\xi_1^{\mathsf B}=W_T/\sqrt T$, and hence
\begin{equation}\label{eq:bb-strict-covariance}
 \Cov(F,W_T^2)\ne0
 \quad\Longrightarrow\quad
 d_{\mean}^{(\infty)}(\RW)-d_{\mean}^{(\infty)}(\mathsf B)\ge\frac{\Cov(F,W_T^2)^2}{2T^2\Var(F)}>0.
\end{equation}
For PCA,
$\xi_1^{\mathsf P}=\sqrt{2/T}\int_0^T\cos(\pi t/(2T))\,\dd W_t$,
and $\Cov(F,(\xi_1^{\mathsf P})^2)\ne0$ is sufficient by
\eqref{eq:strict-second-order-bound}. A coefficient of order $n\ge3$ can also satisfy
\eqref{eq:strict-kernel-condition} when
$\Cov(F,(\xi_j^{\mathsf Q})^2)=0$ for every $j$.

Under \cref{ass:smooth}, $F\in\mathbb D^{2,2}$ by
\cite[Proposition~4.2]{OuyangWang2026submitted}, and the chain rule~\cite[Section~1.2]{nualart2006Malliavin} gives
$\E[D_h^2F]=\E[f''(X_T)(D_hX_T)^2+f'(X_T)D_h^2X_T]$.
When $X_T$ is a Gaussian functional of $W$, the condition in
\cref{thm:strict-mean-limit} reduces to a condition on $f$.

\begin{corollary}\label{cor:gaussian-strict-mean}
Suppose the hypotheses of \cref{thm:strict-mean-limit} hold and
\begin{equation}\label{eq:gaussian-terminal-state}
 X_T=\mu+W(g),\qquad\mu\in\R,\quad g\in\mathbb H,\quad\norm{g}_{\mathbb H}>0,
\end{equation}
where $\mu$ and $g$ are deterministic. For both BB and PCA,
$d_{\mean}^{(\infty)}(\mathsf Q)<d_{\mean}^{(\infty)}(\RW)$
if and only if $f$ is not affine almost everywhere under
$N(\mu,\norm{g}_{\mathbb H}^2)$. For continuous $f$, this is equivalent to
$f$ not being affine on $\R$.
\end{corollary}
\begin{proof}
Write
\[
 F-\E[F]=\sum_{n=1}^\infty a_n\sqrt{n!}\,H_n(W(g)/\norm{g}_{\mathbb H}).
\]
Then $f_n=a_ng^{\otimes n}/(\sqrt{n!}\,\norm{g}_{\mathbb H}^n)$. The function $f$ is not affine under
the Gaussian law exactly when some $a_n\ne0$ with $n\ge2$.
For this $n$, the terms with all indices equal in
\eqref{eq:limiting-mean-gap} give
\[
 d_{\mean}^{(\infty)}(\RW)-d_{\mean}^{(\infty)}(\mathsf Q)
 \ge\frac{(n-1)a_n^2}{\Var(F)\norm{g}_{\mathbb H}^{2n}}
       \sum_{j=1}^\infty|\inner{g}{h_j^{\mathsf Q}}_{\mathbb H}|^{2n}>0,
\]
where positivity follows from completeness and $\norm{g}_{\mathbb H}>0$.
If $f$ is affine under the Gaussian law, only the first chaos remains,
so positive variance gives
$d_{\mean}^{(\infty)}(\mathsf Q)=d_{\mean}^{(\infty)}(\RW)=1$.
A nondegenerate Gaussian density is positive on $\R$; thus a continuous
function that is affine almost everywhere under this law is affine
everywhere.
\end{proof}

For $\dd X_t=b(t)\,\dd t+\sigma(t)\,\dd W_t$ with deterministic
coefficients, \eqref{eq:gaussian-terminal-state} holds with
$\mu=x_0+\int_0^Tb(t)\,\dd t$ and $g=\sigma$, provided
$\int_0^T\sigma(t)^2\,\dd t>0$. The representation \eqref{eq:gaussian-terminal-state} is taken with
respect to the driving Brownian motion.
The following example shows that the limits in
\cref{thm:basis-dimension-limits} can differ between BB and PCA.

\begin{example}\label[example]{ex:quadratic}
Take $\dd X_t=\dd W_t$, $X_0=0$, and $f(x)=x^2-T$.
Then $F^{(m)}(\bm Z)=F=W_T^2-T$ for every $m$, and $\Var(F)=2T^2$.
For any orthonormal basis $(h_j)_{j\ge1}$ of $\mathbb H$, write
$W_T=\sum_j\beta_jW(h_j)$, where
$\beta_j:=\int_0^Th_j(t)\,\dd t$ and $\sum_j\beta_j^2=T$.
The singleton and pair ANOVA terms are
$\beta_j^2(W(h_j)^2-1)$ and $2\beta_i\beta_jW(h_i)W(h_j)$, respectively.
Hence $V_1=2\sum_j\beta_j^4$, $V_2=2(T^2-\sum_j\beta_j^4)$,
$V_k=0$ for $k\ge3$, and $d_{\mean}=2-\sum_j\beta_j^4/T^2$.
For RW, $\beta_j=\sqrt{T/m}$, so
$d_{\mean}^{(m)}(I_m)=2-1/m$. For BB, $\beta_1=\sqrt T$ and all
other coefficients vanish, so $d_{\mean}^{(m)}(\mathsf B_m)=1$.
For the limiting PCA basis,
\[
 \beta_j=\frac{\sqrt{2T}(-1)^{j-1}}{(j-\tfrac12)\pi},
 \qquad
 \sum_{j=1}^\infty\beta_j^4
 =\frac{4T^2}{\pi^4}\sum_{j=1}^\infty(j-\tfrac12)^{-4}
 =\frac23T^2,
\]
since $\sum_{j\ge1}(j-\tfrac12)^{-4}
=16(1-2^{-4})\zeta(4)=\pi^4/6$. 
\Cref{tab:quadratic-limits} lists the limiting
variance ratios of the first and second orders and the limiting mean
dimensions under RW, BB, and PCA.
\end{example}

\begin{table}[!htbp]
\centering
\caption{Limiting first- and second-order variance ratios and limiting
mean dimensions for Example~\ref{ex:quadratic}.}
\label{tab:quadratic-limits}
\small
\begin{tabular}{lrrr}
\toprule
Quantity & RW & BB & PCA \\
\midrule
$\lim_{m\to\infty} V_1^{(m)}(A)/\Var(F)$ & $0$ & $1$ & $2/3$ \\
$\lim_{m\to\infty} V_2^{(m)}(A)/\Var(F)$ & $1$ & $0$ & $1/3$ \\
$\lim_{m\to\infty} d_{\mean}^{(m)}(A)$ & $2$ & $1$ & $4/3$ \\
\bottomrule
\end{tabular}
\end{table}

\section{Superposition dimension}\label{sec:superposition}\label{sec:finite-grid}
We first compare the limits of superposition dimensions as $m\to\infty$ and then bound  them uniformly
over all orthogonal constructions.
For $k\ge1$ and $\mathsf Q\in\{\mathsf B,\mathsf P\}$, define the limiting $k$-th order ANOVA variance
\[
 V_k^{(\infty)}(\mathsf Q):=
 \sum_{n=k}^\infty n!
 \sum_{\substack{\bm j\in\N^n\\\nu(\bm j)=k}}
       |\widehat f_n^{\mathsf Q}(\bm j)|^2.
\]
For $\varepsilon\in(0,1)$, we define the limiting superposition dimensions for construction $\mathsf Q$ and for RW, respectively, by
\begin{equation}\label{eq:limiting-superposition-definition}
\begin{aligned}
 d_{\supdim}^{(\infty)}(\varepsilon;\mathsf Q)
 &:=\min\left\{s\ge1:\sum_{k=1}^sV_k^{(\infty)}(\mathsf Q)
                         \ge(1-\varepsilon)\Var(F)\right\},\\
 d_{\supdim}^{(\infty)}(\varepsilon;\RW)
 &:=\min\left\{s\ge1:\sum_{n=1}^sV_n^{(\infty)}
                         \ge(1-\varepsilon)\Var(F)\right\}.
\end{aligned}
\end{equation}

\begin{theorem}\label{thm:anova-limits}\label{cor:superposition-limit}
Assume \cref{ass:l2}, fix $\varepsilon\in(0,1)$ and
$\mathsf Q\in\{\mathsf B,\mathsf P\}$. Then
\begin{equation}\label{eq:limiting-superposition-order}
 d_{\supdim}^{(\infty)}(\varepsilon;\mathsf Q)
 \le d_{\supdim}^{(\infty)}(\varepsilon;\RW)<\infty.
\end{equation}
\end{theorem}

\begin{proof}
Parseval's identity and $\nu(\bm j)\le n$ give
\begin{equation}\label{eq:limiting-superposition-surplus}
 \sum_{k=1}^sV_k^{(\infty)}(\mathsf Q)
 -\sum_{n=1}^sV_n^{(\infty)}
 =\sum_{n>s}n!\!
   \sum_{\substack{\bm j\in\N^n\\\nu(\bm j)\le s}}
       |\widehat f_n^{\mathsf Q}(\bm j)|^2\ge0.
\end{equation}
Both limiting variance sums equal $\Var(F)$, proving finiteness and
\eqref{eq:limiting-superposition-order}.
\end{proof}

\Cref{thm:anova-limits} concerns BB and PCA. The next result holds for
every orthogonal construction and compares it with RW for all
sufficiently large $m$.

\begin{theorem}\label{thm:superposition-bounds}\label{cor:sup-slack}
Assume \cref{ass:l2} and fix $0<\varepsilon'<\varepsilon<1$.
There exists $C_{\varepsilon'}\ge1$, independent of $m$ and
$A\in\Orth(m)$, such that, for all sufficiently large $m$,
\begin{equation}\label{eq:sup-slack}
 d_{\supdim}^{(m)}(\varepsilon;A)
 \le d_{\supdim}^{(m)}(\varepsilon';I_m)\le C_{\varepsilon'}
 \qquad\text{for every }A\in\Orth(m).
\end{equation}
Moreover, if
$\sum_{n=1}^{d_{\supdim}^{(\infty)}(\varepsilon;\RW)}V_n^{(\infty)}>(1-\varepsilon)\Var(F)$,
then for all sufficiently large $m$, we have
\begin{equation}\label{eq:sup-same-tolerance}
 d_{\supdim}^{(m)}(\varepsilon;A)
 \le d_{\supdim}^{(m)}(\varepsilon;I_m)
 =d_{\supdim}^{(\infty)}(\varepsilon;\RW)
 \qquad\text{for every }A\in\Orth(m).
\end{equation}
\end{theorem}

\begin{proof}
Set $V_n^{(m)}(I_m):=0$ for $n>m$. By
\cite[Theorem~4.12(a)]{OuyangWang2026submitted}, for every fixed $n\ge1$,
$\lim_{m\to\infty}V_n^{(m)}(I_m)=V_n^{(\infty)}$.
Moreover, $\sum_{|\alpha|=n}w_{\alpha,m}(I_m)$ is the variance of the
$n$-th Wiener chaos component of $F^{(m)}(\bm Z)$, so \cref{ass:l2} gives
$\lim_{m\to\infty}\sum_{|\alpha|=n}w_{\alpha,m}(I_m)=V_n^{(\infty)}$
for each $n\ge1$. Since both sequences are nonnegative and sum to
$\Var(F^{(m)}(\bm Z))$, which converges to $\Var(F)=\sum_{n=1}^\infty V_n^{(\infty)}$,
Scheff\'e's lemma yields
\begin{equation}\label{eq:rw-anova-limit}
 \lim_{m\to\infty}\sum_{n=1}^\infty|V_n^{(m)}(I_m)-V_n^{(\infty)}|=0,
 \qquad
 \lim_{m\to\infty}\sum_{n=1}^\infty
 \left|\sum_{|\alpha|=n}w_{\alpha,m}(I_m)-V_n^{(\infty)}\right|=0.
\end{equation}

Since orthogonal transformations preserve each Hermite chaos and
$|\supp(\alpha)|\le|\alpha|$, \eqref{eq:anova-hermite} gives
\begin{equation}\label{eq:anova-chaos-lower-bound}
 \sum_{k=1}^sV_k^{(m)}(A)
 \ge\sum_{0<|\alpha|\le s}w_{\alpha,m}(A)
 =\sum_{0<|\alpha|\le s}w_{\alpha,m}(I_m),
 \qquad A\in\Orth(m).
\end{equation}
Hence, for every $A\in\Orth(m)$ and $1\le s\le m$,
$\sum_{k=1}^s(V_k^{(m)}(I_m)-V_k^{(m)}(A))
\le\sum_{n=1}^\infty|V_n^{(m)}(I_m)-\sum_{|\alpha|=n}w_{\alpha,m}(I_m)|$,
whose right-hand side has limit $0$ by the triangle inequality and
\eqref{eq:rw-anova-limit}. Since $\lim_{m\to\infty}\Var(F^{(m)}(\bm Z))=\Var(F)>0$,
for all sufficiently large $m$ this difference is at most
$(\varepsilon-\varepsilon')\Var(F^{(m)}(\bm Z))$ uniformly in $A$ and $s$. Taking
$s=d_{\supdim}^{(m)}(\varepsilon';I_m)$ gives
$d_{\supdim}^{(m)}(\varepsilon;A)\le d_{\supdim}^{(m)}(\varepsilon';I_m)$.
Choose an integer $C_{\varepsilon'}\ge1$ with
$\sum_{n=1}^{C_{\varepsilon'}}V_n^{(\infty)}>(1-\varepsilon')\Var(F)$.
By \eqref{eq:rw-anova-limit},
$d_{\supdim}^{(m)}(\varepsilon';I_m)\le C_{\varepsilon'}$ for all
sufficiently large $m$, proving \eqref{eq:sup-slack}.

Finally, set $s:=d_{\supdim}^{(\infty)}(\varepsilon;\RW)$ and suppose
$\sum_{n=1}^sV_n^{(\infty)}>(1-\varepsilon)\Var(F)$.
By \eqref{eq:anova-chaos-lower-bound} and the second $\ell^1$ limit
above, $\sum_{k=1}^sV_k^{(m)}(A)>(1-\varepsilon)\Var(F^{(m)}(\bm Z))$ for all
sufficiently large $m$ and every $A\in\Orth(m)$, so
$d_{\supdim}^{(m)}(\varepsilon;A)\le s$. If $s>1$, then
$\sum_{n=1}^{s-1}V_n^{(\infty)}<(1-\varepsilon)\Var(F)$, and
\eqref{eq:rw-anova-limit} gives
$d_{\supdim}^{(m)}(\varepsilon;I_m)\ge s$ for all sufficiently large $m$
(which is trivial if $s=1$). Taking $A=I_m$ yields
$d_{\supdim}^{(m)}(\varepsilon;I_m)=s$, which proves
\eqref{eq:sup-same-tolerance}.
\end{proof}

Under \cref{ass:smooth}, the tolerance margin in \eqref{eq:sup-slack}
can be taken of order $\Delta t$ for each $m$, as shown by the next proposition.

\begin{proposition}\label{prop:superposition-comparison}
Assume \cref{ass:smooth}. There exists $C\ge0$, independent of
$m$, $A\in\Orth(m)$, and $s$, such that
\begin{equation}\label{eq:superposition-comparison}
 \sum_{k=1}^sV_k^{(m)}(A)
 \ge\sum_{k=1}^sV_k^{(m)}(I_m)-C\Delta t,
 \qquad 1\le s\le m.
\end{equation}
If $\Var(F^{(m)}(\bm Z))>0$ and $0<\varepsilon'<1-C\Delta t/\Var(F^{(m)}(\bm Z))$, then,
for $\varepsilon=\varepsilon'+C\Delta t/\Var(F^{(m)}(\bm Z))$, we have
\begin{equation}\label{eq:sup-finite-grid}
 d_{\supdim}^{(m)}(\varepsilon;A)
 \le d_{\supdim}^{(m)}(\varepsilon';I_m).
\end{equation}
\end{proposition}

\begin{proof}
By \eqref{eq:anova-chaos-lower-bound} and \eqref{eq:rw-collision-bound},
\[
\begin{aligned}
 \sum_{k=1}^s\bigl(V_k^{(m)}(I_m)-V_k^{(m)}(A)\bigr)
 &\le\sum_{\substack{|\supp(\alpha)|\le s\\|\alpha|>s}}
              w_{\alpha,m}(I_m)\\
 &\le\sum_{\alpha\ne0}(|\alpha|-|\supp(\alpha)|)
              w_{\alpha,m}(I_m)\le C\Delta t.
\end{aligned}
\]
At $s=d_{\supdim}^{(m)}(\varepsilon';I_m)$ this proves
\eqref{eq:sup-finite-grid} after division by $\Var(F^{(m)}(\bm Z))$.
\end{proof}

\section{Numerical examples}\label{sec:numerics}

We illustrate the main results on four examples. On refined time grids, i.e., when $m$ is large, the
BB truncation dimension stays bounded while the RW truncation dimension grows linearly in $m$, and BB has a smaller mean dimension than RW. In all examples, BB then has smaller RQMC errors than RW on refined grids.
\Cref{sec:num-brownian} uses functions of $W_1$, for which all dimensions have closed forms. \Cref{sec:digital-option} revisits the digital option of
Papageorgiou~\cite{Papageorgiou2002}, for which BB is less accurate than RW in QMC on
coarse grids. \Cref{sec:num-bs,sec:num-langevin} consider the Black--Scholes
model and an overdamped Langevin equation. We compare RW, BB, and PCA, except
for the digital option, where we compare RW and BB.

We use uniform dyadic grids with $T=1$ and the variance tolerance
$\varepsilon=0.05$ for effective dimension.
For RQMC, we use scrambled Sobol' points~\cite{owen1997a,sobol1967distribution}.
We measure the sampling error relative to the expectation $\mu_m:=\E[F^{(m)}(\bm Z)]$ on
the grid by the root mean squared error (RMSE)
\[
 \left\{\frac1R\sum_{r=1}^R
 (\widehat\mu_{m,N}^{A,(r)}-\mu_m)^2\right\}^{1/2},
\]
where $\widehat\mu_{m,N}^{A,(r)}$ is the estimate from $N$ points in the
$r$-th of $R=64$ independent replications, with the construction
determined by the orthogonal matrix $A$. In plots
against $N$, dashed lines show the reference slope $-1$.
\Cref{app:numerical-details} gives the formulas and the estimation methods.

\subsection{Brownian motion case}\label{sec:num-brownian}

Consider $\dd X_t=\dd W_t$ and $X_0=0$. The terminal EM state equals
$W_1$ for every $m$, so
\begin{equation}\label{eq:brownian-integrand}
 F^{(m)}(\bm Z)=f\!\left(m^{-1/2}\sum_{i=1}^m Z_i\right),
 \qquad Z_i\sim N(0,1)\ \hbox{independently}.
\end{equation}
As in \cite[Section~5.1]{OuyangWang2026submitted}, we take the following
functions as $f$
\begin{equation}\label{eq:brownian-payoffs}
 f_1(x):=\sin(\omega x),\quad f_2(x):=\cos(\omega x),\quad
 f_3(x):=e^{-\beta x^2},\qquad \omega,\beta>0.
\end{equation}
These functions satisfy \cref{ass:smooth}. 

Since $F^{(m)}(\bm Z)$ depends on $\bm Z$ only through $W_1$, all effective dimensions have closed forms. Denote by $p_{j,m}^A$ the squared coefficient
of the $j$-th input in $W_1$. It equals $1/m$ for $I_m$ and
$\ind_{\{j=1\}}$ for $\mathsf B_m$, and for $\mathsf P_m$ it is
\begin{equation}\label{num:eq:brownian-weights}
 p_{j,m}:=\frac1{m(2m+1)}\cot^2\!\left(\frac{(2j-1)\pi}{4m+2}\right),
 \qquad\text{with}\quad p_j:=\lim_{m\to\infty}p_{j,m}
 =\frac2{\pi^2(j-\tfrac12)^2}.
\end{equation}
Let $Y,Y_\rho$ be jointly Gaussian with standard normal marginals
and correlation $\rho\in[0,1]$. Define $ K_f(\rho):=\frac{\Cov(f(Y),f(Y_\rho))}{\Var(f(Y))}.$ By \cref{num:brownian},
\begin{equation}\label{eq:brownian-dimensions}
\begin{aligned}
 d_{\mean}^{(m)}(A)&=\sum_{j=1}^m\bigl[1-K_f(1-p_{j,m}^A)\bigr],\\
 d_{\trdim}^{(m)}(\varepsilon;A)
 &=\min\Bigl\{s:K_f\Bigl(\sum_{j\le s}p_{j,m}^A\Bigr)\ge1-\varepsilon\Bigr\}.
\end{aligned}
\end{equation}
For $\varepsilon\in(0,1)$, let $q_\varepsilon\in(0,1)$ be the unique
solution of $K_f(q_\varepsilon)=1-\varepsilon$.
For BB, the truncation and mean dimensions equal one for every $m$.
For RW, the truncation dimension is $\lceil mq_\varepsilon\rceil$, so it grows linearly in $m$. For PCA, the mean dimension converges to
$d_{\mean}^{(\infty)}(\mathsf P)=\sum_{j\ge1}[1-K_f(1-p_j)]$, and the
truncation dimension converges to $\min\{s:\sum_{j\le s}p_j\ge q_\varepsilon\}$
when the crossing is strict.

\Cref{tab:brownian-limits} gives the mean dimensions and their limits.
\Cref{tab:brownian-truncation} presents the truncation dimensions. Both use
the four parameter choices of \cite[Table~1]{OuyangWang2026submitted}. The RW
mean dimension increases with $m$ to its limit. For $\sin(10x)$, it is about
$16$ at $m=16$, $95$ at $m=1024$, and $100$ in the limit, while the PCA limit
is about $8$ and BB has mean dimension one. The RW truncation dimension
$\lceil mq_{0.05}\rceil$ is close to $m$, while the PCA truncation dimension
stays bounded. A bounded truncation dimension can still be large: the PCA
limit for $\sin(10x)$ is $396$.

\begin{table}[!htbp]

\centering
\caption{Mean dimensions and their limits for $f(W_1)$.
BB has dimension one throughout.}
\label{tab:brownian-limits}
\small
\begin{tabular}{llrrrr}
\toprule
$f(x)$&Construction&$m=16$&$m=128$&$m=1024$&Limit\\
\midrule
$\sin(0.4x)$&RW&1.0077&1.0084&1.0085&1.0085\\
&PCA&1.0020&1.0022&1.0023&1.0023\\
$\cos x$&RW&2.0765&2.1529&2.1626&2.1640\\
&PCA&1.3189&1.3575&1.3626&1.3634\\
$e^{-x^2}$&RW&2.8388&3.1004&3.1364&3.1416\\
&PCA&1.4553&1.5165&1.5247&1.5259\\
$\sin(10x)$&RW&15.9691&69.3973&95.2723&100.0000\\
&PCA&5.7668&7.6192&7.9320&7.9786\\
\bottomrule
\end{tabular}
\end{table}

\begin{table}[!htbp]

\centering
\caption{Truncation dimensions at $\varepsilon=0.05$.
BB has dimension one throughout.}
\label{tab:brownian-truncation}
\small
\begin{tabular}{llrrrr}
\toprule
$f(x)$&Construction&$m=16$&$m=128$&$m=1024$&Limit\\
\midrule
$\sin(0.4x)$&RW&16&122&974&$\infty$\\
&PCA&3&4&5&5\\
$\cos x$&RW&16&125&1000&$\infty$\\
&PCA&5&8&9&9\\
$e^{-x^2}$&RW&16&126&1008&$\infty$\\
&PCA&6&11&13&13\\
$\sin(10x)$&RW&16&128&1024&$\infty$\\
&PCA&13&65&218&396\\
\bottomrule
\end{tabular}
\end{table}

\begin{figure}[!htbp]

\centering
\includegraphics[width=\textwidth]{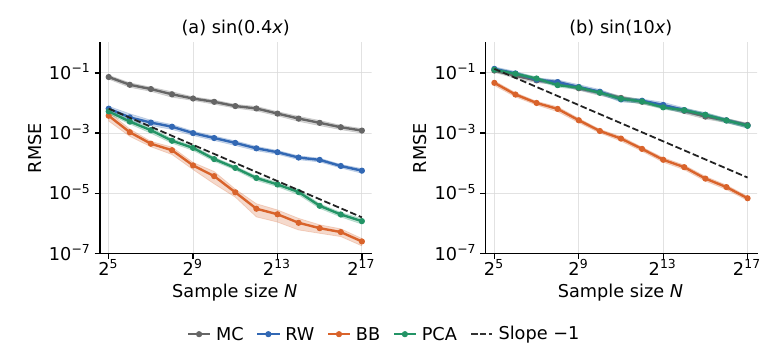}
\caption{Sampling errors for the functions in
\eqref{eq:brownian-integrand}--\eqref{eq:brownian-payoffs} at $m=128$.
Both panels use the same logarithmic scale. The dashed black line has
slope $-1$.}
\label{fig:compact-brownian-sampling}
\end{figure}

\Cref{fig:compact-brownian-sampling} compares the RMSEs for the
two sine payoffs at $m=128$, showing how the effective dimensions in
\cref{tab:brownian-limits,tab:brownian-truncation} are reflected in the
RQMC convergence. For $\sin(0.4x)$, both BB and PCA have small mean
and truncation dimensions and decay at roughly slope $-1$, while RW has
a large truncation dimension and yields larger errors.
For $\sin(10x)$, the MC, RW, and PCA curves nearly coincide across
the tested sample sizes, whereas BB maintains a decay close to slope $-1$.
For a scrambled digital net, the RQMC variance is controlled by the
MC variance $\Var(F^{(m)}(\bm Z))/N$ through the net's gain coefficients acting on
the multiresolution ANOVA
components~\cite{owen1997a,Owen2023PracticalQMC,PanOwen2023Gain}.
When the effective dimensions are large, as for RW and PCA on
$\sin(10x)$, the tested sample sizes $N$ are too small for the scrambled
Sobol' points to stratify the dominant components, so the RQMC error
reverts to the MC rate $O(N^{-1/2})$ up to the gain coefficients. In
contrast, BB keeps both effective dimensions equal to one and preserves
the near-$N^{-1}$ decay.

\subsection{A digital option}\label{sec:digital-option}

As discussed after
\cref{thm:mean-near-max}, for the digital option, BB performs worse than RW on coarse grids ($m=2,64,128$) in QMC as demonstrated in Papageorgiou~\cite[Section~3]{Papageorgiou2002}.
We revisit the digital option mentioned there and  increase \(m\) to see what happens on refined grids.
We consider the digital option with initial asset price $100$, drift $0.045$, volatility
$0.3$, and $T=1$. Using exact geometric Brownian motion values on the grid,
we define
\begin{equation}\label{eq:digital-payoff}
\begin{aligned}
 S_t&:=100e^{0.3W_t},\qquad t_j:=j/m,\\
 P_m&:=\frac1m\sum_{j=1}^m
          S_{t_j}\ind_{\{S_{t_j}>S_{t_{j-1}}\}}.
\end{aligned}
\end{equation}
The payoff depends on the direction of each price increment.
Under RW, its discontinuities lie on the coordinate planes $Z_j=0$;
BB changes their orientation.

By \cref{app:digital-calculations}, $P_m$ satisfies
\cref{ass:l2}. Hence, by \cref{thm:truncation-dichotomy}, the BB truncation
dimension stays bounded while the RW truncation dimension grows linearly in
$m$. The first Wiener chaos carries more than $95\%$ of the limiting
variance, so, by \cref{thm:superposition-bounds}, the superposition dimension
at tolerance $0.05$ is one under every construction for all
sufficiently large $m$. Since $P_m\notin\mathbb D^{1,2}$, the results of
\cref{sec:mean-superposition} do not apply, and we estimate the mean
dimensions numerically.

We use $m=2^3,\ldots,2^{14}$. We estimate the truncation and mean
dimensions from $24$ independent batches of $256$ MC paths. For the
truncation dimension, the conditional expectations and the variance are
computed analytically. 
For the mean dimension, we use the estimator of \cref{num:four-design}
with first-order Hermite control variates.
For RQMC, RW and BB use  the same scrambled Sobol' points, and  the RMSE
is computed by $64$ independent randomizations.

\begin{figure}[!htbp]

\centering
\includegraphics[width=0.49\linewidth]{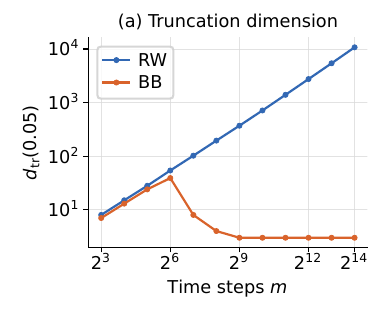}\hfill%
\includegraphics[width=0.49\linewidth]{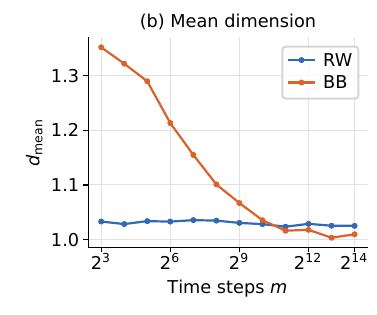}
\caption{The truncation dimension (left) and the mean dimension (right)
for the digital option \eqref{eq:digital-payoff}.
The truncation tolerance is $0.05$.}
\label{fig:digital-option}
\end{figure}

\Cref{fig:digital-option} shows comparable truncation
dimensions under RW and BB for $m\le64$. However, for $m\ge512$, they
differ markedly: the BB truncation dimension is $3$, while the RW
truncation dimension reaches $10740$ at $m=16384$, consistent with
the theory. The BB mean dimension decreases from $1.3517$ at
$m=8$ to $1.0097$ at $m=16384$, while the RW mean
dimensions stay close to $1.03$, with $1.0252$ at $m=16384$. Thus BB
has the larger mean dimension on coarse grids and the smaller one on
the finest grids.

\begin{figure}[!htbp]
\centering
\includegraphics[width=0.49\linewidth]{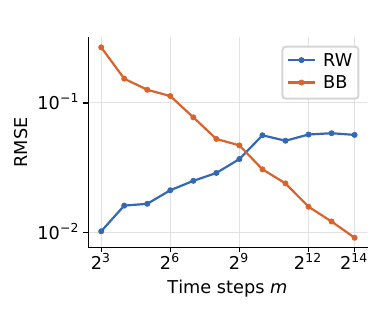}
\caption{RQMC RMSE for the digital option
\eqref{eq:digital-payoff}, with $m=2^3,\ldots,2^{14}$.
Each RQMC estimate uses $1024$ points, and RMSE is estimated from
$64$ independent randomizations.}
\label{fig:digital-rqmc}
\end{figure}

\Needspace{4\baselineskip}
\Cref{fig:digital-rqmc} shows the behavior
of the RQMC error as the time grid is refined. For $m\le512$, our
observation is consistent with that of
Papageorgiou~\cite{Papageorgiou2002}: BB has a larger RMSE than
RW. As $m$ increases, however, the two error curves move in opposite
directions: the RW RMSE rises and then levels off, whereas the BB RMSE
decreases steadily across the tested grids. Consequently, for
$m\ge1024$, BB has the smaller RMSE. At $m=16384$, the RMSEs are
$0.05666$ for RW and $0.00912$ for BB, more than a sixfold
reduction.

This reversal illustrates the main theme of the paper. For a
discontinuous payoff, QMC accuracy depends on both the discontinuity
structure and the effective dimensions. When $m$ is small, the
discontinuity structure is dominant: under RW the jumps across $Z_j=0$
are aligned with the coordinate axes, which favors QMC
accuracy~\cite{wang2013}, whereas BB rotates these discontinuities away
from the axes and also has a larger mean dimension
(\cref{fig:digital-option}). As $m$ grows, each individual jump in
\eqref{eq:digital-payoff} shrinks at order $1/m$ and $P_m$ approaches
the smooth limiting functional $\frac12\int_0^1S_t\,\dd t$ in $L^2$
(\cref{app:digital-calculations}), so the influence of the coordinate
discontinuities weakens and the effective dimensions become dominant.
In particular, the mean dimension under BB drops below that of RW, while
\cref{thm:truncation-dichotomy} accounts for the widening contrast in
truncation dimension seen in \cref{fig:digital-option}: bounded for BB
versus linear growth in $m$ for RW. Once the grid is sufficiently
refined, BB concentrates the variance onto a few leading coordinates and
outperforms RW, showing that the negative findings of
Papageorgiou~\cite{Papageorgiou2002} reflect coarse grids rather than
the refined-grid regime.

\subsection{The Black--Scholes call option}\label{sec:num-bs}

As in \cite[Section~5.2]{OuyangWang2026submitted}, consider
\begin{equation}\label{eq:num-bs-model}
 \dd X_t=rX_t\,\dd t+\nu X_t\,\dd W_t,\qquad f(x)=(x-K)^+,
\end{equation}
with $X_0=K=100$, $r=0.05$, $\nu=0.2$, and $T=1$.
We use the undiscounted payoff and the full EM product as an approximation to $X_T$,
\begin{equation}\label{eq:num-bs-em-product}
 \widetilde X_T=X_0\prod_{i=1}^m(1+r\Delta t+\nu\sqrt{\Delta t}\,Z_i).
\end{equation}
\begin{figure}[!htbp]

\centering
\includegraphics[width=\textwidth]{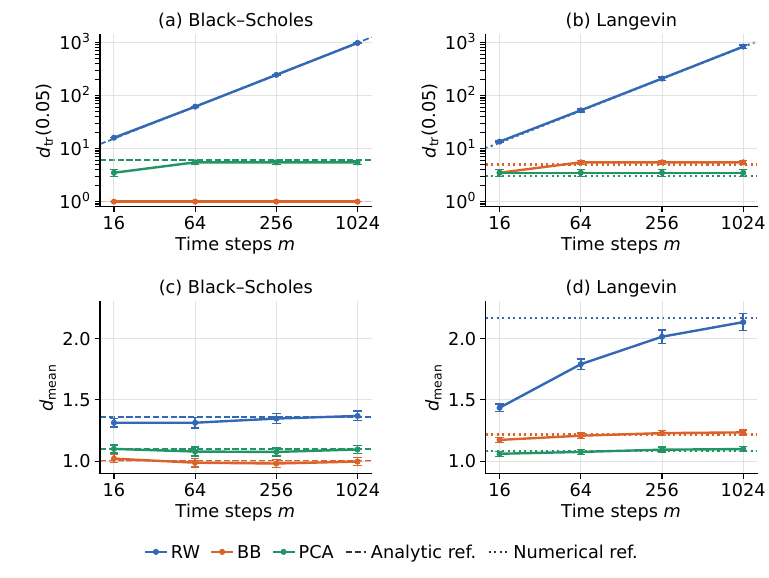}
\caption{Truncation and mean dimensions for the Black--Scholes
call option \eqref{eq:num-bs-model} and the overdamped
Langevin model \eqref{eq:num-langevin}.
Each row has a common vertical scale. Top-row bars give truncation dimension
bounds, and bottom-row bars give $95\%$ confidence intervals for the mean dimension.
Dashed lines give the Black--Scholes limiting references;
dotted lines give the Langevin numerical references.}
\label{fig:compact-application-dimensions}
\end{figure}

By \cite[Corollary~4.13 and Example~4.14]{OuyangWang2026submitted},
\cref{ass:d12} holds, so
\cref{thm:truncation-dichotomy,thm:basis-dimension-limits} apply,
with limiting references computed in \cref{num:bs}.
\Cref{fig:compact-application-dimensions}(a) and~(c) confirm both
predictions: the RW truncation dimension grows linearly with $m$,
whereas the BB and PCA truncation dimensions stay bounded at small
values, and the mean dimensions closely track their limits with BB
smallest, followed by PCA and RW. Because the exact terminal state $X_T$
depends on $W$ only through $W_T$, BB concentrates almost all variance
onto the first coordinate, driving both its truncation and mean
dimensions to one.

\begin{figure}[!htbp]

\centering
\includegraphics[width=\textwidth]{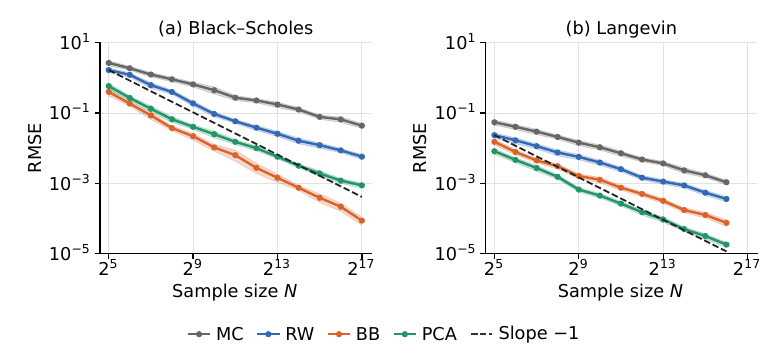}
\caption{Comparisons of MC and RQMC errors for the
Black--Scholes call option \eqref{eq:num-bs-model} (left) and the
overdamped Langevin model \eqref{eq:num-langevin} (right) at $m=64$,
with a common logarithmic RMSE scale. The targets are the expected call
payoff under the $m$-step EM scheme \eqref{eq:num-bs-em-product}
and the exact Langevin expectation $1$. 
Dashed lines have slope $ -1$.}
\label{fig:compact-application-sampling}
\end{figure}

For the RMSE, the target $\mu_m=\E[f(\widetilde X_T)]$ is computed
numerically by Fourier inversion (\cref{num:bs}).
\Cref{fig:compact-application-sampling}(a) shows that the
effective-dimension ordering translates directly into RQMC accuracy:
across all tested sample sizes, BB achieves the smallest RMSE and decays
slightly faster than the $N^{-1}$ reference, PCA tracks slope $-1$, and
RW converges more slowly with much larger errors. 

\subsection{An overdamped Langevin equation}\label{sec:num-langevin}

Consider the double-well model as in
\cite[Section~5.3]{OuyangWang2026submitted}
\begin{equation}\label{eq:num-langevin}
\begin{aligned}
 \dd X_t&=-V'(X_t)\,\dd t+\frac12\,\dd W_t,\qquad X_0=0,\\
 V(x)&=\sqrt{1+x^2}-\frac{2x^2}{1+x^2},\qquad
 f(x)=1+\frac12\tanh x.
\end{aligned}
\end{equation}
The coefficients and the payoff satisfy \cref{ass:smooth}. The
drift is bounded and the diffusion coefficient is a nonzero constant, so $X_1$
has full support and $F$ has positive variance. The drift is odd, so both
the solution and the EM recursion are symmetric about zero. Since $f(x)+f(-x)=2$, we have $\E[F]=\E[F^{(m)}(\bm Z)]=1$ for every $m$.
We use this exact value in calculating the RMSE.

The reference values are computed in \cref{num:nonlinear-limits}
(with the RW limiting mean dimension from
\cite[Appendix~D.1]{OuyangWang2026submitted}). Unlike the Black--Scholes
model, the nonlinear drift makes $X_1$ depend on the whole Brownian path
rather than only on $W_1$. Even so,
\cref{fig:compact-application-dimensions}(b) and~(d) confirm the same
asymptotic behavior: the RW truncation dimension grows linearly with
$m$, while those of BB and PCA remain bounded at small values, and both
BB and PCA yield much smaller mean dimensions than RW on all tested
grids. In contrast to Black--Scholes, however, PCA achieves smaller
truncation and mean dimensions than BB.

\Cref{fig:compact-application-sampling}(b) shows the Langevin sampling
errors, which again mirror the effective dimensions: both
BB and PCA substantially outperform RW, and PCA achieves the smallest
RMSE while closely tracking the $N^{-1}$ slope. Hence PCA is more accurate than BB
for Langevin, while BB is more accurate for Black--Scholes, in line with the
mean dimensions. In both models, BB and PCA are much more accurate than RW.
\FloatBarrier

\section{Conclusion}\label{sec:conclusion}

Earlier studies show that BB does not always outperform RW for a fixed, relatively
small number of time steps. We have shown that
BB has an advantage over RW in effective dimension on refined time grids,
i.e., when $m$ is large.
Under \cref{ass:l2}, the RW truncation dimension grows
linearly with the number of time steps, while the BB truncation
dimension remains bounded for every fixed variance tolerance.
Under \cref{ass:d12}, the limiting mean dimension under
BB is smaller than or equal to that under RW, with strict
inequality characterized by
\cref{thm:strict-mean-limit}. Under \cref{ass:l2,ass:smooth},
the mean dimension
under an arbitrary construction is uniformly bounded
by the RW mean dimension plus $C/m$
for all sufficiently large $m$; see \eqref{eq:mean-near-max}.
Under \cref{ass:l2}, the superposition dimensions are uniformly bounded,
and \cref{thm:superposition-bounds} compares them with RW using an
arbitrarily small tolerance margin, and with the same
tolerance when the limiting
cumulative variance strictly exceeds the threshold. The limiting superposition
dimensions under BB and PCA are at most that under RW
(\cref{cor:superposition-limit}).
These results partially explain why BB improves QMC for SDEs on refined time grids, and they also hold for PCA.
In this paper, we explain the effect of these constructions through
their effective dimensions. Whether the advantage of BB and PCA on
refined time grids can be characterized directly in terms of QMC
convergence rates is left for future work.

\appendix
\section{Proofs of Lemmas~\ref{lem:bb-directions} and~\ref{lem:pca-directions}}\label[appendix]{app:constructions}

\begin{proof}[Proof of \cref{lem:bb-directions}]
Each function in \eqref{eq:bb-haar} has unit norm. Disjoint supports
give orthogonality. For nested supports, the coarser function is
constant on the finer support and the finer function has zero integral.
The first $2^J$ functions therefore form an orthonormal basis of the
$2^J$-dimensional space of dyadic step functions. These spaces have
dense union in $L^2(0,T)$, which proves completeness.

For $a=kT/2^\ell$, $b=(k+1)T/2^\ell$, and $c=(a+b)/2$,
\[
 W(h_{2^\ell+k+1}^{\mathsf B})
 =\frac{2W_c-W_a-W_b}{\sqrt{b-a}},
 \qquad W(h_1^{\mathsf B})=\frac{W_T}{\sqrt T}.
\]
Solving for $W_c$ gives the midpoint recursion in
\cref{sec:framework}. The variables $W(h_j^{\mathsf B})$ are independent
standard Gaussians. For $m=2^J$, the columns of \eqref{eq:bb-map} are
\begin{equation}\label{eq:bb-columns}
\begin{aligned}
 (\mathsf B_m)_{i1}&=m^{-1/2},\\
 (\mathsf B_m)_{i,2^\ell+k+1}
 &=\begin{cases}
  \sqrt{2^\ell/m},&km/2^\ell<i\le(2k+1)m/2^{\ell+1},\\
  -\sqrt{2^\ell/m},&(2k+1)m/2^{\ell+1}<i\le(k+1)m/2^\ell,\\
  0,&\text{otherwise}.
 \end{cases}
\end{aligned}
\end{equation}
Here $1\le i\le m$, $0\le\ell<J$, and $0\le k<2^\ell$.
Indeed, $(\mathsf B_m)_{ij}=(\Delta t)^{-1/2}
\int_{t_{i-1}}^{t_i}h_j^{\mathsf B}(t)\,\dd t$.
Hence $\mathsf B_m$ is orthogonal and
$h_{j,m}^{\mathsf B}=h_j^{\mathsf B}$ for $j\le m$.
When $J=0$, $\mathsf B_1=[1]$.
\end{proof}

\begin{proof}[Proof of \cref{lem:pca-directions}]
By \eqref{eq:pca-factor},
$\mathsf P_m\mathsf P_m^\top=L_m^{-1}\Sigma_mL_m^{-\top}=I_m$,
so $\mathsf P_m$ is orthogonal.
Define $R_m:=\Sigma_m/\Delta t$. For $m\ge2$,
\[
 R_m^{-1}=\Delta t\,L_m^{-\top}L_m^{-1}
 =\begin{pmatrix}
 2&-1&&&\\
 -1&2&-1&&\\
 &\ddots&\ddots&\ddots&\\
 &&-1&2&-1\\
 &&&-1&1
 \end{pmatrix}.
\]
For $m=1$, $R_1^{-1}=(1)$. In both cases the eigenvalue equation is
$-v_{i-1}+2v_i-v_{i+1}=\mu v_i$, with $v_0=0$ and $v_{m+1}=v_m$.
Substituting $v_i=\sin(i\theta)$ gives
$\mu=4\sin^2(\theta/2)$, and the last boundary condition becomes
$2\sin(\theta/2)\cos((m+\tfrac12)\theta)=0$.
Its $m$ roots in $(0,\pi)$ are
$\theta_{j,m}:=(2j-1)\pi/(2m+1)$, $1\le j\le m$.
Their eigenvalues are distinct. The identity
\[
 \sum_{i=1}^m\sin^2(i\theta_{j,m})
 =\frac m2-
   \frac{\sin(m\theta_{j,m})\cos((m+1)\theta_{j,m})}
        {2\sin\theta_{j,m}}
 =\frac{2m+1}{4}
\]
gives the normalized eigensystem
\begin{equation}\label{eq:pca-eigensystem}
 \lambda_{j,m}=\frac{\Delta t}{4\sin^2(\theta_{j,m}/2)},
 \qquad (V_m)_{ij}=\frac{2}{\sqrt{2m+1}}\sin(i\theta_{j,m}).
\end{equation}
The eigenvalues decrease with $j$, and each eigenvector has positive
first component, as specified in \cref{sec:framework}.
Since $L_m^{-1}$ takes first differences and divides by
$\sqrt{\Delta t}$, \eqref{eq:pca-factor} yields
\[
 (\mathsf P_m)_{ij}
 =\frac{2}{\sqrt{2m+1}}
 \frac{\sin(i\theta_{j,m})-\sin((i-1)\theta_{j,m})}
      {2\sin(\theta_{j,m}/2)}.
\]
Thus
\begin{equation}\label{eq:pca-O}
 (\mathsf P_m)_{ij}
 =\frac{2}{\sqrt{2m+1}}
    \cos\bigl((i-\tfrac12)\theta_{j,m}\bigr).
\end{equation}
On $t\in(t_{i-1},t_i]$, \eqref{eq:construction-directions} gives
\[
 h_{j,m}^{\mathsf P}(t)
 =\frac{2}{\sqrt{(2m+1)\Delta t}}
   \cos\!\left((i-\tfrac12)\frac{(2j-1)\pi}{2m+1}\right).
\]
Define $\beta_j:=(j-\tfrac12)\pi/T$,
$x_{i,m}:=(i-\tfrac12)\Delta t$, and $\gamma_m:=2m/(2m+1)$.
The phase is $\gamma_m\beta_jx_{i,m}$ and the prefactor is
$\sqrt{2/T}\sqrt{\gamma_m}$. Since
\[
 |\gamma_mx_{i,m}-t|
 \le\frac{T}{2m+1}+\frac{T}{2m},
 \qquad 1-\sqrt{\gamma_m}\le\frac1{2m+1},
\]
the bound $|\cos x-\cos y|\le|x-y|$ implies
\begin{equation}\label{eq:pca-direction-error}
 \|h_{j,m}^{\mathsf P}-h_j^{\mathsf P}\|_{\mathbb H}
 \le\sqrt2\left(\frac1{2m+1}+\frac{(2j-1)\pi}{2m}\right).
\end{equation}
This proves \eqref{eq:pca-limit} for every fixed $j$.

Direct integration proves orthonormality of $(h_j^{\mathsf P})_{j\ge1}$.
To prove completeness, let $g\in\mathbb H$ be orthogonal to every
$h_j^{\mathsf P}$ and extend $g$ evenly to $(-T,T)$.
The functions $(2T)^{-1/2}\exp(i(n+\tfrac12)\pi t/T)$,
$n\in\mathbb Z$, form an orthonormal basis of $L^2(-T,T)$: they are
the Fourier basis multiplied by $\exp(i\pi t/(2T))$.
The even extension has zero sine coefficients, and its cosine
coefficients vanish by assumption. Hence it is zero, proving
completeness on $(0,T)$.
\end{proof}

\section{Numerical formulas and estimation}
\label[appendix]{app:numerical-details}

\subsection{Brownian motion}
\label{num:brownian}

For jointly Gaussian variables $Y,Y_\rho$ with standard normal marginals
and correlation $\rho\in[0,1]$, define
\begin{equation}\label{eq:brownian-covariance}
 \mu_f:=\E[f(Y)],\qquad V_f:=\Var(f(Y)),\qquad
 K_f(\rho):=\frac{\Cov(f(Y),f(Y_\rho))}{V_f}.
\end{equation}
Consider $f(\sum_ja_jZ_j)$ with independent standard normal $Z_j$,
$\sum_ja_j^2=1$, and $p_{j,m}^A=a_j^2$. Replacing $Z_j$ by an
independent copy yields correlation $1-p_{j,m}^A$, and keeping only the
first $s$ coordinates yields correlation $\sum_{j\le s}p_{j,m}^A$.
Combined with \cref{num:four-design}, this proves
\eqref{eq:brownian-dimensions}. With $a=\omega^2$, direct Gaussian
integration gives
\begin{equation}\label{num:eq:brownian-covariances}
\begin{aligned}
 K_{f_1}(\rho)&=\frac{\sinh(a\rho)}{\sinh a},\qquad
 K_{f_2}(\rho)=\frac{\cosh(a\rho)-1}{\cosh a-1},\\
 K_{f_3}(\rho)&=
 \frac{\{(1+2\beta)^2-4\beta^2\rho^2\}^{-1/2}-(1+2\beta)^{-1}}{V_{f_3}},
\end{aligned}
\end{equation}
and the moments
\[
\begin{array}{c|cc}
 f&\mu_f&V_f\\ \hline
 \sin(\omega x)&0&(1-e^{-2a})/2\\
 \cos(\omega x)&e^{-a/2}&(1-e^{-a})^2/2\\
 e^{-\beta x^2}&(1+2\beta)^{-1/2}&(1+4\beta)^{-1/2}-(1+2\beta)^{-1}.
\end{array}
\]
For RW, $p_{j,m}^{A}=1/m$ gives
$d_{\mean}^{(m)}(I_m)=m[1-K_f(1-1/m)]$ and
$d_{\mean}^{(\infty)}(\RW)=K_f'(1)$.
The PCA weights \eqref{num:eq:brownian-weights} follow by summing the
columns of \eqref{eq:pca-O}, and dominated convergence (using
$0\le1-K_f(1-p)\le K_f'(1)p$) yields the PCA limits.

\subsection{The digital option}\label{app:digital-calculations}

The logarithmic drift is zero, so each indicator in
\eqref{eq:digital-payoff} has conditional mean $1/2$ given
$\cF_{t_{j-1}}^W$. Centering these indicators and using
$\|S_{t_j}-S_{t_{j-1}}\|_2\le C/\sqrt m$ gives
$\|P_m-\frac1{2m}\sum_{j=1}^mS_{t_{j-1}}\|_2\le C/\sqrt m$
with $C$ independent of $m$.
Consequently, $P_m\to\frac12\int_0^1S_t\,\dd t$ in $L^2$ as
$m\to\infty$, and the limit has positive variance.
As a function of the RW inputs, $P_m$ has a jump of size
$S_{t_{j-1}}/m$ across $Z_j=0$, so $P_m\notin\mathbb D^{1,2}$.
For the limiting payoff, Gaussian integration gives a
first-chaos variance fraction of at least $0.09/(e^{0.09}-1)>0.95$.

\subsection{Reference values for the SDE examples}\label{num:bs}

For Black--Scholes, $F=f(X_T)$ depends on $W$ only through $W_T$.
Write $F=g(W_T/\sqrt T)$ with
$g(z)=(X_0e^{(r-\nu^2/2)T+vz}-K)^+$ and $v:=\nu\sqrt T$. As in
\cref{num:brownian}, with $K_g$ defined by \eqref{eq:brownian-covariance},
\[
\begin{aligned}
 d_{\mean}^{(\infty)}(\RW)&=K_g'(1)=\frac{v^2\E[X_T^2\ind_{\{X_T>K\}}]}{\Var(F)},\\
 d_{\mean}^{(\infty)}(\mathsf B)&=1,\qquad
 d_{\mean}^{(\infty)}(\mathsf P)=\sum_j\{1-K_g(1-p_j)\},
\end{aligned}
\]
and the RW fraction $\tau_{0.05}/T$ solves $K_g(\rho)=0.95$.
These quantities are evaluated by numerical quadrature, and the EM
expectation $\mu_m$ under \eqref{eq:num-bs-em-product} is computed by
Fourier inversion.

\paragraph{Langevin reference values.}\label{num:nonlinear-limits}
For RW, we write $u_q(r,x):=\E_x[f(X_r)^q]$, $q=1,2$, so that
$\E[\Var(F\mid\cF_t^W)]=u_2(1,0)-\E[u_1(1-t,X_t)^2]$ and
$\tau_{0.05}$ solves $\E[\Var(F\mid\cF_{\tau_{0.05}}^W)]=0.05\Var(F)$;
we compute these quantities and $d_{\mean}^{(\infty)}(\RW)$ by
solving the backward equations of
\cite[Appendix~D.1]{OuyangWang2026submitted}. For BB and PCA, the
reference dimensions in \cref{fig:compact-application-dimensions} are
estimated at $m=2048$ using the leading coordinates $W(h_j^{\mathsf Q})$.

\subsection{Estimation and uncertainty}\label{num:four-design}

Write $G:=F^{(m)}\circ A$. Let $\bm Z^{[s]}$ keep the first
$s$ coordinates of $\bm Z$ and replace the others by an independent copy,
and let $\bm Z^{(j)}$ replace only the $j$-th coordinate. Then
\[
 \cR_{s,m}(A)=\tfrac12\E[(G(\bm Z)-G(\bm Z^{[s]}))^2],\qquad
 T_j(A):=\tfrac12\E[(G(\bm Z)-G(\bm Z^{(j)}))^2],
\]
and the mean dimension is $\sum_jT_j(A)/\Var(G)$~\cite{liu2006MeanDimension}.
We estimate $\cR_{s,m}(A)$ and $T_j(A)$ by Monte Carlo using shared
Gaussian draws across constructions, and construct $95\%$ confidence
intervals from the resulting sample standard errors. In the RQMC
experiments, each replication uses the first $N$ points of a scrambled
Sobol' sequence ($N=2^5,\ldots,2^{17}$, or up to $2^{16}$ for Langevin),
shared across RW, BB, and PCA.

\FloatBarrier

\bibliographystyle{siamplain}
\bibliography{references}

\begin{thebibliography}{10}

\bibitem{AcworthBroadieGlasserman1998}
{\sc P.~A. Acworth, M.~Broadie, and P.~Glasserman}, {\em A comparison of some
  {Monte Carlo} and quasi {Monte Carlo} techniques for option pricing}, in
  Monte Carlo and Quasi-Monte Carlo Methods 1996, Springer, New York, 1998,
  pp.~1--18, \url{https://doi.org/10.1007/978-1-4612-1690-2_1}.

\bibitem{caflisch1997Valuation}
{\sc R.~E. Caflisch, W.~Morokoff, and A.~B. Owen}, {\em Valuation of
  mortgage-backed securities using {{Brownian}} bridges to reduce effective
  dimension}, Journal of Computational Finance, 1 (1997), pp.~27--46,
  \url{https://doi.org/10.21314/JCF.1997.005}.

\bibitem{dick2010}
{\sc J.~Dick and F.~Pillichshammer}, {\em Digital Nets and Sequences.
  Discrepancy Theory and Quasi–Monte Carlo Integration}, Cambridge University
  Press, Cambridge, 2010.

\bibitem{Durrett2010}
{\sc R.~Durrett}, {\em Probability: Theory and Examples}, Cambridge University
  Press, 4th~ed., 2010, \url{https://doi.org/10.1017/CBO9780511779398}.

\bibitem{glasserman2004}
{\sc P.~Glasserman}, {\em {M}onte {C}arlo Methods in Financial Engineering},
  Springer, New York, 2004.

\bibitem{he2014Good}
{\sc Z.~He and X.~Wang}, {\em Good path generation methods in quasi-{{Monte
  Carlo}} for pricing financial derivatives}, SIAM Journal on Scientific
  Computing, 36 (2014), pp.~B171--B197,
  \url{https://doi.org/10.1137/13091556X}.

\bibitem{Hlawka1972}
{\sc E.~Hlawka and R.~Mück}, {\em Über eine transformation von
  gleichverteilten folgen {II}}, Computing, 9 (1972), pp.~127--138.

\bibitem{karatzas1991brownian}
{\sc I.~Karatzas and S.~E. Shreve}, {\em Brownian Motion and Stochastic
  Calculus}, vol.~113 of Graduate Texts in Mathematics, Springer, 2nd~ed.,
  1991.

\bibitem{kuo2010Decompositions}
{\sc F.~Y. Kuo, I.~H. Sloan, G.~W. Wasilkowski, and H.~Wo{\'z}niakowski}, {\em
  On {{Decompositions}} of {{Multivariate Functions}}}, Mathematics of
  Computation, 79 (2010), pp.~953--966,
  \url{https://doi.org/10.1090/S0025-5718-09-02319-9}.

\bibitem{liu2006MeanDimension}
{\sc R.~Liu and A.~B. Owen}, {\em Estimating mean dimensionality of analysis of
  variance decompositions}, Journal of the American Statistical Association,
  101 (2006), pp.~712--721, \url{https://doi.org/10.1198/016214505000001410}.

\bibitem{Niederreiter1992}
{\sc H.~Niederreiter}, {\em Random Number Generation and Quasi-Monte Carlo
  Methods}, SIAM, Philadelphia, PA, 1992.

\bibitem{nualart2006Malliavin}
{\sc D.~Nualart}, {\em The {{Malliavin}} Calculus and Related Topics},
  Probability and Its Applications, Springer, Berlin ; New York, 2nd~ed., 2006.

\bibitem{ouyang2026randomly}
{\sc D.~Ouyang, J.~Dick, and Z.~Ye}, {\em Randomly shifted lattice rules for
  sdes with constant diffusion: error bounds uniform in time discretization and
  dimension}, 2026, \url{https://arxiv.org/abs/2611.07424},
  \url{https://arxiv.org/abs/2611.07424}.

\bibitem{ouyang2026sdeqmc}
{\sc D.~Ouyang, Z.~Pan, and Z.~He}, {\em Quasi-{Monte Carlo} for {SDE}
  simulation: Error analysis and dimensionality reduction}, 2026,
  \url{https://arxiv.org/abs/2606.24207}.

\bibitem{OuyangWang2026submitted}
{\sc D.~Ouyang and X.~Wang}, {\em Why quasi-{Monte Carlo} can remain effective
  in {SDE} simulation: An effective dimension perspective}.
\newblock {SSRN} preprint 7591678, 2026,
  \url{https://doi.org/10.2139/ssrn.7591678}.

\bibitem{ouyang2024achieving}
{\sc D.~Ouyang, X.~Wang, and Z.~He}, {\em Achieving high convergence rates by
  quasi-{Monte Carlo} and importance sampling for unbounded integrands}, SIAM
  Journal on Numerical Analysis, 62 (2024), pp.~2393--2414,
  \url{https://doi.org/10.1137/23M1622489}.

\bibitem{owen1997a}
{\sc A.~B. Owen}, {\em Monte carlo variance of scrambled net quadrature}, SIAM
  Journal on Numerical Analysis, 34 (1997), pp.~1884--1910.

\bibitem{owen2006a}
{\sc A.~B. Owen}, {\em Halton sequences avoid the origin}, SIAM Review, 48
  (2006), pp.~487--503, \url{https://doi.org/10.1137/S0036144504441573}.

\bibitem{Owen2023PracticalQMC}
{\sc A.~B. Owen}, {\em Practical Quasi-Monte Carlo Integration},
  \url{https://artowen.su.domains/mc/practicalqmc.pdf}, 2023.

\bibitem{PanOwen2023Gain}
{\sc Z.~Pan and A.~B. Owen}, {\em The nonzero gain coefficients of {Sobol}'s
  sequences are always powers of two}, Journal of Complexity, 75 (2023),
  p.~101700, \url{https://doi.org/10.1016/j.jco.2022.101700}.

\bibitem{Papageorgiou2002}
{\sc A.~Papageorgiou}, {\em The {Brownian} bridge does not offer a consistent
  advantage in quasi-{Monte Carlo} integration}, J. Complexity, 18 (2002),
  pp.~171--186, \url{https://doi.org/10.1006/jcom.2001.0631}.

\bibitem{sobol1967distribution}
{\sc I.~M. Sobol'}, {\em On the distribution of points in a cube and the
  approximate evaluation of integrals}, USSR Computational Mathematics and
  Mathematical Physics, 7 (1967), pp.~86--112,
  \url{https://doi.org/10.1016/0041-5553(67)90144-9}.

\bibitem{wang2006Effects}
{\sc X.~Wang}, {\em On the effects of dimension reduction techniques on some
  high-dimensional problems in finance}, Operations Research, 54 (2006),
  pp.~1063--1078, \url{https://doi.org/10.1287/opre.1060.0334}.

\bibitem{wang2009Dimension}
{\sc X.~Wang}, {\em Dimension reduction techniques in quasi-{Monte Carlo}
  methods for option pricing}, INFORMS Journal on Computing, 21 (2009),
  pp.~488--504, \url{https://doi.org/10.1287/ijoc.1080.0304}.

\bibitem{wang2003effectivea}
{\sc X.~Wang and K.-T. Fang}, {\em The effective dimension and quasi-{{Monte
  Carlo}} integration}, Journal of Complexity, 19 (2003), pp.~101--124,
  \url{https://doi.org/10.1016/S0885-064X(03)00003-7}.

\bibitem{WangSloan2007}
{\sc X.~Wang and I.~H. Sloan}, {\em {Brownian} bridge and principal component
  analysis: Towards removing the curse of dimensionality}, IMA J. Numer. Anal.,
  27 (2007), pp.~631--654, \url{https://doi.org/10.1093/imanum/drl044}.

\bibitem{wang2010QuasiMonte}
{\sc X.~Wang and I.~H. Sloan}, {\em Quasi-{{Monte Carlo}} methods in financial
  engineering: An equivalence principle and dimension reduction}, Operations
  Research, 59 (2011), pp.~80--95,
  \url{https://doi.org/10.1287/opre.1100.0853}.

\bibitem{wang2013}
{\sc X.~Wang and K.~S. Tan}, {\em Pricing and hedging with discontinuous
  functions: Quasi--{Monte Carlo} methods and dimension reduction}, Management
  Science, 59 (2013), pp.~376--389,
  \url{https://doi.org/10.1287/mnsc.1120.1568}.

\end{thebibliography}
\end{document}